\documentclass[12pt]{article}

\usepackage{amssymb}
\usepackage[figuresright]{rotating}
\usepackage{bm}
\usepackage{amsthm}
\usepackage{threeparttable}
\usepackage{amsmath}
\usepackage{mathrsfs}
\usepackage{natbib}
\usepackage{epstopdf}
\usepackage{hyperref}
\usepackage{setspace}
\usepackage{geometry}
\usepackage{enumitem}
\usepackage{color}
\usepackage{dsfont}

\usepackage{multirow}
\usepackage{booktabs}

\newtheorem{theorem}{Theorem}

\theoremstyle{definition}

\global\long\def\b#1{{\bf \bm{\mathit{#1}}}}

\global\long\def\bE{\b E}

\global\long\def\bI{\b I}

\global\long\def\bx{\b x}
\global\long\def\bX{\b X}

\global\long\def\bY{\b Y}

\global\long\def\bu{\b u}

\global\long\def\bv{\b v}

\global\long\def\bmu{\b{\mu}}

\global\long\def\bGamma{\b{\Gamma}}

\global\long\def\bSigma{\b{\Sigma}}

\global\long\def\calN{\mathcal{N}}

\global\long\def\h#1{\hat{#1}}

\global\long\def\hd{\h d}

\global\long\def\hbeta{\h{\beta}}

\global\long\def\N{\calN}

\global\long\def\T{\top}

\global\long\def\tr{\operatorname{tr}}

\global\long\def\E{\operatorname{E}}

\global\long\def\Var{\operatorname{Var}}

\global\long\def\Cov{\operatorname{Cov}}

\global\long\def\matvec{\operatorname{vec}}

\global\long\def\dequ{\stackrel{d}{=}}

\global\long\def\iidsim{\stackrel{\text{i.i.d.}}{\sim}}

\global\long\def\rsep{r=1,\dots,p}

\global\long\def\isep{i=1,\dots,n}

\newcommand{\bey}{\begin{eqnarray}}
\newcommand{\eey}{\end{eqnarray}}
\newcommand{\beyn}{\begin{eqnarray*}}
\newcommand{\eeyn}{\end{eqnarray*}}

\allowdisplaybreaks

\newcommand{\Hcal}{\mathcal{H}}

\newcommand{\ind}{\mathbf{1}}
\newcommand{\dd}{\,\mathrm{d}}

\newcommand{\asto}{\xrightarrow{\mathrm{a.s.}}}

\newcommand{\dto}{\xrightarrow{\mathcal{D}}}
\newcommand{\norm}[1]{\left\lVert #1\right\rVert}
\newcommand{\abs}[1]{\left\lvert #1\right\rvert}
\newcommand{\inner}[2]{\left\langle #1,#2\right\rangle}
\DeclareMathOperator{\MMD}{MMD}

\title{Marginal Homogeneity Tests for Dependent Repeated Observations on Separable Metric Spaces via Maximum Mean Discrepancy
\footnote{
Corresponding Author: 
Zhiping Qiu (zpqiu128@fjnu.edu.cn).
}
}

\author{\footnotesize Dahan Ye$^{1}$, Zhiping Qiu$^{1}$, and Jin-Ting Zhang$^{2}$
\\ {\footnotesize $^{1}$ School of Mathematics and Statistics, Fujian Normal University, Fuzhou, Fujian, China}
\\ {\footnotesize $^{2}$ Department of Statistics and Data Science, National University of Singapore, Singapore}
}

\date{}

\begin{document}
\setlength{\baselineskip}{19pt}
\maketitle

\begin{spacing}{1.25}

\begin{abstract}
{\footnotesize
Repeated observations taking values in a general separable metric space are increasingly common across many scientific and technological fields. A core statistical problem is testing marginal homogeneity of the underlying distributions across repeated measurements. The main challenge is that repeated observations from the same individual are intrinsically dependent, so classical tests based on the i.i.d. assumption are not directly applicable. Developing dependence-robust testing procedures for general metric spaces remains an important open problem. In this paper, we develop a novel test statistic based on the maximum mean discrepancy (MMD) for marginal homogeneity testing with dependent repeated observations in general separable metric spaces, and adopt the Welch–Satterthwaite approach to approximate its null calibration. We derive the asymptotic null distribution of the test statistic and verify its finite-sample performance through extensive simulations and a real-data application. The method extends MMD testing to dependent repeated measures in general metric spaces, offering theoretical guarantees and computational efficiency.}
\end{abstract}

\noindent \textbf{Keywords}: Distribution equality; Repeated observations; Maximum mean discrepancy; Separable metric spaces; Welch-Satterthwaite chi-square approximation.

\section{Introduction}\label{intro.sec}

Testing whether several random variables share a common distribution is an important and long-standing issue in statistical inference, with widespread utility in biostatistics \citep{heller2016consistent}, econometrics \citep{zhang2024testing}, causal inference \citet{abadie2002bootstrap}, and machine learning \citet{gretton2012kernel}. The classical approach to this problem is based on the empirical distribution function (EDF). In the one-dimensional Euclidean space, numerous well-known approaches have been developed; see, for example, Kolmogorov–Smirnov-type tests and Cramér–von Mises-type tests \citep{cramer1928composition, vonmises1931, kolmogorov1933sulla, smirnov1939estimation, anderson1952asymptotic, anderson1954test, fan1996test, lehmann2005testing, bera2013smooth}; rank-based nonparametric tests \citep{wilcoxon1945individual, mann1947test, hajek1999theory}; and f-divergence-based tests \citep{kullback1951information, renyi1961measures, kullback1997information, wang2005divergence, liese2006divergences, nguyen2010estimating, levin2017markov}. 

In multivariate and high-dimensional settings, this problem becomes substantially more challenging because of the lack of a canonical total ordering and the curse of dimensionality. To address these issues, four main classes of approaches have emerged as dominant frameworks in the literature: distance- and kernel-based methods \citep{szekely2004testing}, projection-based methods \citep{hall2002permutation, liu2015two, kim2020robust}, multivariate rank-based extensions \citep{hallin2002optimal, liu2022logrank, seguy2025multivariate}, and f-divergence-based tests \citep{liese2006divergences, nguyen2010estimating}. In particular, distance- and kernel-based methods have emerged as the most actively developed family among these paradigms for modern distribution comparison, as they preserve the geometric interpretability and omnibus detection power inherent to distance-based statistics while extending applicability far beyond standard Euclidean data to accommodate complex structured and non-Euclidean data types. Within distance- and kernel-based procedures, the energy distance-based test and the kernel maximum mean discrepancy (MMD) test are the two main types. The energy distance-based test was first developed by \citet{szekely2004testing} and \citet{szekely2013energy} using pairwise Euclidean distances between observations, and it is widely regarded as a generalization of the classical Cramér distance \citep{cramer1928composition}. The kernel MMD test was first proposed by \citet{gretton2009fast} and \citet{gretton2012kernel}; it generalizes this by embedding probability distributions into a reproducing kernel Hilbert space (RKHS) and defining divergence as the norm of the difference between the corresponding kernel mean embeddings. These two tests were initially developed in separate communities, but \citet{sejdinovic2013equivalence} later showed that the energy distance is a special case of MMD induced by a distance kernel, formally bridging the two frameworks. When moving to the high-dimensional case, \citet{ramdas2015decreasing} provided the first systematic characterization of the deteriorating power of distance and kernel tests in high dimensions; \citet{chakraborty2021new} developed generalized high-dimensional Energy Distance and MMD metrics tailored to detect beyond-second-moment differences when $p$ and $n$ diverge together; \citet{zhu2021permutation} analyzed permutation-based kernel tests in high dimensions; and \citet{gao2023two} further established a central limit theorem for studentized MMD in the high-dimensional regime where both $n$ and $d$ diverge. 

All of the above tests are designed for standard Euclidean spaces only. However, as structured, non-vectorial data types become more prevalent, extending distance- and kernel-based tests to specialized non-Euclidean spaces and, ultimately, to general separable metric spaces has recently attracted considerable interest. For example, \citet{pelletier2024manifold} proposed the manifold energy two-sample test, extending the energy distance framework to Riemannian manifolds; \citet{zhou2024new} established a two-sample MMD test valid over arbitrary separable metric spaces, and \citet{zhang2024testing} further generalized the framework to $k$-sample settings, greatly broadening the applicability of kernel methods for distribution equality testing. \citet{xu2025asymptotic} studied asymptotic distribution-free theories for MMD-type statistics, providing conditions under which the null distribution can be approximated without permutation.

These contributions have laid important groundwork for testing the equality of several random variables. Yet their theoretical validity and finite-sample performance depend critically on the assumption that observations are independently and identically distributed, which may be too restrictive in practice. A prominent example arises in the analysis of EEG data related to motor movement/imagery \citep{SchalkEtAl2009}, described in Section 4. The dataset contains 64-channel EEG recordings from 109 volunteers across various motor execution (ME) and motor imagery (MI) tasks. Because multiple task conditions are recorded from the same individual, measurements within the same subject are inherently correlated, directly violating the independence assumption underlying standard tests. As \citet{ji2027glht} demonstrate, naively applying conventional testing methods to correlated data as if they were independent leads to systematically inflated Type I error rates and severely distorted statistical power. Compounding this problem, the independence assumption is notoriously difficult to verify empirically. Therefore, there is a clear need for rigorous inference procedures that remain reliable even in the presence of within-unit dependence. Several works in the literature have addressed this topic; for example, \citet{martinez2011repeated, smaga2019repeated, smaga2020note, acal2023basis, smaga2024SIT} considered repeated-measures analysis for univariate functional data; 
\citet{qiu2026global, ji2027glht} considered the equality testing problem for mean vector
functions and the general linear hypothesis testing problem for multivariate functional data with repeated observations. Nevertheless, these methods are limited to standard Euclidean spaces, and developing dependence-robust testing procedures for general metric spaces remains an open problem. 

In this paper, we make a first attempt to address this issue. We develop a nonparametric framework for testing equality of distributions with dependent repeated observations on general separable metric spaces, with the following distinct features. First, we construct an MMD test statistic tailored to block-dependent repeated-measurement structures. Without imposing parametric assumptions on the dependence structure and requiring only kernel positive definiteness and no additional Euclidean structure assumptions, we establish the key statistical properties of the test, extending the applicability of MMD-based distribution testing from independent samples to the repeated-observations setting. This fills the gap in dependence-robust distribution testing beyond Euclidean settings. Second, we adopt the Welch–Satterthwaite approximation to approximate the null distribution of the test statistic. This method fully retains the within-unit dependence structure and substantially reduces computational complexity while maintaining accurate Type I error control in finite samples. 
Third, we conduct extensive simulation studies to systematically evaluate the proposed method's Type I error control and power across varying dependence strengths, sample sizes, dimensions, and numbers of replicates. We further demonstrate its practical utility and effectiveness via an empirical analysis of EEG data.

The rest of the paper is organized as follows. The proposed test procedure and the main theoretical results are presented in Section~\ref{main.sec}. Sections~\ref{simu.sec} and \ref{appl.sec} present simulation studies and a real-data application, respectively. Section~\ref{remark.sec} concludes the paper, and all technical proofs are deferred to the Appendix.

\section{Main Results}\label{main.sec}

\subsection{Hypothesis testing problem}\label{subsec:Test-statistic}

Consider the separable metric space $\mathcal{X}$  with metric $d$, and let $\mathcal{X}^k=\underbrace{\mathcal{X}\times\cdots\times \mathcal{X}}_{k\text{ times}}$ denote its $k$-fold Cartesian product. Suppose that 
$\textbf{X}_i=(\textbf{X}_{i1}, \ldots, \textbf{X}_{ik})^{\top}\in\mathcal{X}^k$, $i=1,\ldots,n$, are independent and identically distributed samples from a joint probability measure $\Pi$ on $\mathcal{X}^k$. Let $P_j$ denote the $j$th marginal distribution of $\Pi$, $j=1,\ldots,k$. Then for each $j$, $\textbf{X}_{1j},\ldots, \textbf{X}_{nj}\iidsim P_j$. The problem of interest is to test whether the $k$ probability measures are the same:
\bey\label{eq:hypotheses}
H_0:P_1=\cdots=P_k \qquad \text{versus}\qquad H_1:P_\alpha\neq P_\beta,\quad \text{for some }1\leq\alpha<\beta\leq k.
\eey
Here, note that our framework (\ref{eq:hypotheses}) differs from existing ones. Most existing procedures assume that $\textbf{X}_{i1}, \ldots, \textbf{X}_{ik}$ are mutually independent, whereas our framework allows them to be dependent. This dependence creates additional challenges: how
to incorporate correlation into the test statistic, and how to derive and approximate its asymptotic null distribution. In addition, this general framework accommodates various data types. For example, if $\mathcal{X}=\mathbb{R}^p$, $\textbf{X}_{i\alpha}$ represents a multivariate or high-dimensional random vector; if $\mathcal{X}=L^2(\mathcal{I})$, $X_{i\alpha}$ corresponds to a random function on $\mathcal{I}$. Furthermore, this testing problem have wide interest in practice, e.g., in the EEG data related to motor movement/imagery mentioned above, let $P_j$ denote the probability measure of the observed 64-channel EEG recordings from 109 volunteers under each task. Then, if we want to determine whether the probability measures of the EEG recordings differ significantly between the ME and MI tasks, this scenario aligns naturally with the hypothesis-testing framework in (\ref{eq:hypotheses}).

\subsection{Test statistic}
Let $K:\mathcal{X}\times\mathcal{X}\to\mathbb{R}$ be a characteristic reproducing kernel, namely a symmetric positive definite function on $\mathcal{X}\times\mathcal{X}$ whose associated mean embedding is injective. Let $\Hcal$ denote the unique reproducing kernel Hilbert space (RKHS) induced by $K(\cdot, \cdot)$ \citep{Wainwright2019} with the inner-product as $\langle\bu, \bv\rangle_{\Hcal}$, for any $\bu, \bv\in\Hcal$. Write $\phi(\bx)=K(\bx,\cdot): \mathcal{X} \rightarrow \Hcal$ as the canonical feature mapping and denote the induced samples of $\textbf{X}_i$ under this map by $\textbf{Y}_i=(\textbf{Y}_{i1}, \ldots, \textbf{Y}_{ik})$, where $\textbf{Y}_{i\alpha}=\phi(\textbf{X}_{i\alpha})$, $i=1,\ldots,n, \alpha=1, \ldots, k$. 
Define the mean embedding of $P_\alpha$ in $\Hcal$ as
$\bmu_\alpha=\E[\phi(\textbf{X}_{i\alpha})],\alpha=1,\ldots, k$. Based on the ``probability-determining" property of the characteristic reproducing kernel \citep{gretton2012kernel}, for any $1\leq\alpha<\beta\leq k$, define the squared MMD of the two marginal probability measures $P_\alpha$ and $P_\beta$ as $\MMD^2(P_\alpha,P_\beta)=\norm{\bmu_\alpha-\bmu_\beta}_{\Hcal}^2$, where $\norm{\bu}_{\Hcal}=\sqrt{\langle\bu, \bu\rangle}$ denotes the $L^2$-norm of $\bu$; then \citet{gretton2012kernel} showed that $P_\alpha=P_\beta\Longleftrightarrow \MMD^2(P_\alpha,P_\beta)=0$, that is, $\bmu_\alpha=\bmu_\beta$. Building on this, the testing problem in (\ref{eq:hypotheses}) is equivalent to testing
\bey\label{eqvihypo}
H_0:\bmu_1=\cdots=\bmu_k \qquad \text{versus}\qquad H_1:\bmu_\alpha\neq\bmu_\beta,\quad \text{for some }1\leq\alpha<\beta\leq k,
\eey
based on the induced samples $\textbf{Y}_i, i=1,\ldots, n$.

To construct the test statistic for (\ref{eqvihypo}) based on the induced samples $\textbf{Y}_i, i=1,\ldots, n$, write
\bey\label{eq:global-discrepancy}
D_k(P_1,\ldots,P_k)=\sum_{1\leq\alpha<\beta\leq k}\norm{\bmu_\alpha-\bmu_\beta}_{\Hcal}^2.
\eey
Note that $D_k(P_1,\ldots,P_k)=0$ if and only if $\bmu_1=\cdots=\bmu_k$, and for $i\neq j$, since $\textbf{X}_i$ and $\textbf{X}_j$ are independent, we have
\beyn
&&\E\!\left[\inner{\textbf{Y}_{i\alpha}-\textbf{Y}_{i\beta}}{\textbf{Y}_{j\alpha}-
\textbf{Y}_{j\beta}}_{\Hcal}\right]=
\E\!\left[\inner{\phi(\textbf{X}_{i\alpha})-\phi(\textbf{X}_{i\beta})}
{\phi(\textbf{X}_{j\alpha})-\phi(\textbf{X}_{j\beta})}_{\Hcal}\right]\\
&=&\inner{\E\!\left[\phi(\textbf{X}_{i\alpha})-\phi(\textbf{X}_{i\beta})\right]}
{\E\!\left[\phi(\textbf{X}_{j\alpha})-\phi(\textbf{X}_{j\beta})\right]}_{\Hcal}
=\norm{\bmu_\alpha-\bmu_\beta}_{\Hcal}^2.
\eeyn
Thus, we construct the following test statistic:
\bey\label{teststat}
T_n&=&\frac{2}{n-1}\sum_{1\leq i<j\leq n}\sum_{1\leq\alpha<\beta\leq k}\inner{\textbf{Y}_{i\alpha}-\bY_{i\beta}}{\textbf{Y}_{j\alpha}-\textbf{Y}_{j\beta}}_{\Hcal}\nonumber\\
&=&\frac{2}{n-1}\sum_{1\leq i<j\leq n}\sum_{1\leq\alpha<\beta\leq k}\inner{\phi(\textbf{X}_{i\alpha})-\phi(\textbf{X}_{i\beta})}
{\phi(\textbf{X}_{j\alpha})-\phi(\textbf{X}_{j\beta})}_{\Hcal}.
\eey
The test statistic (\ref{teststat}) cannot be computed directly, since the canonical feature map $\phi(\cdot)$ is defined implicitly via the reproducing kernel. Fortunately, the reproducing property leads to,
$\inner{\phi(\bx)}{\phi(\bx')}_{\Hcal}=K(\bx, \bx')$ for all $\bx, \bx'\in \mathcal{X}$.
Therefore, for $1\leq i<j\leq n$, if let
\beyn\label{eq:matched-kernel}
H(\textbf{X}_i,\textbf{X}_j):=\sum_{1\leq\alpha<\beta\leq k}\Bigl[K(\textbf{X}_{i\alpha},\textbf{X}_{j\alpha})-K(\textbf{X}_{i\alpha},\textbf{X}_{j\beta})
-K(\textbf{X}_{i\beta},\textbf{X}_{j\alpha})+K(\textbf{X}_{i\beta}, \textbf{X}_{j\beta})\Bigr].
\eeyn
Then the test statistic $T_n$ can then be written as
\bey\label{teststat.equ}
T_n&=&\frac{2}{n-1}\sum_{1\leq i<j\leq n}\sum_{1\leq\alpha<\beta\leq k}\Bigl[\inner{\phi(\textbf{X}_{i\alpha})}{\phi(\textbf{X}_{j\alpha})}_{\Hcal}
-\inner{\phi(\textbf{X}_{i\alpha})}{\phi(\textbf{X}_{j\beta})}_{\Hcal}\nonumber\\
& &\qquad\qquad\qquad-\inner{\phi(\textbf{X}_{i\beta})}{\phi(\textbf{X}_{j\alpha})}_{\Hcal}
+\inner{\phi(\textbf{X}_{i\beta})}{\phi(\textbf{X}_{j\beta})}_{\Hcal}\Bigr]\nonumber\\
&=&\frac{2}{n-1}\sum_{1\leq i<j\leq n}H(\textbf{X}_i, \textbf{X}_j).
\eey
Thus, $T_n$ can be computed entirely from kernel evaluations, without explicitly evaluating $\phi(\cdot)$. In addition, for any positive integer $m$, any $\textbf{X}_1,\ldots,\textbf{X}_m\in\mathcal{X}^k$, and any real numbers $c_1,\ldots,c_m$, we have
\beyn
&&\sum_{r=1}^{m}\sum_{s=1}^{m}c_rc_sH(\textbf{X}_r,\textbf{X}_s)\\*
&=&\sum_{1\leq\alpha<\beta\leq k}\inner{\displaystyle\sum_{r=1}^{m}c_r\bigl[\phi(\textbf{X}_{r\alpha})-\phi(\textbf{X}_{r\beta})\bigr]}
{\displaystyle\sum_{s=1}^{m}c_s\bigl[\phi(\textbf{X}_{s\alpha})-\phi(\textbf{X}_{s\beta})\bigr]}_{\Hcal}\\*
&=&\sum_{1\leq\alpha<\beta\leq k}\norm{\sum_{r=1}^{m}c_r\bigl[\phi(\textbf{X}_{r\alpha})-\phi(\textbf{X}_{r\beta})\bigr]}_{\Hcal}^2\geq0.
\eeyn
Moreover, by the symmetry of $K$, we have $H(\textbf{X},\textbf{X}')=H(\textbf{X}', \textbf{X})$ for any $\textbf{X},\textbf{X}'\in \mathcal{X}^k$. Thus, $T_n$ is a second-order U-statistic with the symmetric, positive semidefinite kernel $H(\cdot, \cdot)$.
%

\subsection{Asymptotical null distribution}\label{null.sec}

To derive the asymptotic null distribution of $T_n$, we impose the following conditions:
\begin{enumerate}[label=(C\arabic*),ref=C\arabic*]
	\item\label{cond:null} The null hypothesis holds, that is, $P_1=\cdots=P_k=P$.
	\item\label{cond:bounded} \(\E[H^2(\mathbf{X}, \mathbf{X}')] < \infty\).
\end{enumerate}
Condition \ref{cond:null} assumes that the null hypothesis $H_0$ in (\ref{eq:hypotheses}) holds and that the common probability measure is $P$. Condition \ref{cond:bounded} is imposed to satisfy the assumptions of Mercer's expansion \citep{Wainwright2019}. Then $H(\textbf{X}, \textbf{X}')$ admits the following Mercer expansion: 
\bey\label{merc.exp}
H(\textbf{X}, \textbf{X}') = \sum_{r=1}^{\infty} \lambda_r \psi_r(\textbf{X}) \psi_r(\textbf{X}'),
\eey
where $\lambda_1, \lambda_2, \ldots$ are the eigenvalues of $H(\textbf{X}, \textbf{X}')$ and $\psi_1(\textbf{X}), \psi_2(\textbf{X}), \ldots$ are the associated orthonormal eigen-elements, meaning
\begin{equation}\label{merc.exps}
\int_{\mathcal{X}^{k}} H(\textbf{X}, \textbf{X}') \psi_r(\textbf{X}) \Pi(\mathrm{d}\textbf{X}) = \lambda_r \psi_r(\textbf{X}'), \quad \int_{\mathcal{X}^{k}} \psi_r(\textbf{X}) \psi_s(\textbf{X}) \Pi(\mathrm{d}\textbf{X}) = \delta_{rs}, \quad r, s = 1, 2, \ldots, 
\end{equation}
where $\delta_{rs} = 1$ if $r = s$ and $0$ otherwise. 

Throughout this paper, let $\chi^2_d$ denote the chi-squared distribution with $d$ degrees of freedom, and write ``$\dto$" and $\overset{d}{=}$ for convergence in distribution and equality in distribution, respectively. Under the conditions above, we establish the following theorem characterizing the asymptotic null distribution of $T_n$.
\begin{theorem}\label{thm:null-limit}
	Under Conditions~(\ref{cond:null})--(\ref{cond:bounded}), as $n\to\infty$, we have $T_n\dto T$ with
\beyn
T\dequ\sum_{r=1}^{\infty}\lambda_r\left(A_r-1\right),~~\text{where}~~A_1, A_2, \cdots\iidsim \chi^2_1.
\eeyn
\end{theorem}

\subsection{Approximating the null distributions}\label{approx.sec}
Theorem~\ref{thm:null-limit} indicates that $T$ is a $\chi^2$-type mixture with unknown coefficients; thus, its quantiles are not directly available. We therefore approximate its distribution using the
three-cumulant-matched chi-square approximation proposed by \citet{Zhang2005}. 
The key idea is to approximate the distribution of $T$ by that of $R=\beta_0+\beta_1\chi_d^2$, with the parameters $\beta_0$, $\beta_1$, and $d$ determined by matching the first three cumulants of $T$ and $R$. However, to make this approximation applicable to moderate or small sample sizes, we instead match the first three cumulants of $T_n$ and $R$ to determine the parameters $\beta_0$, $\beta_1$, and $d$. We thus first present the first three cumulants of $T_n$ in the following theorem. 

\begin{theorem}\label{thm:cumulants}
Under Conditions~(\ref{cond:null})--(\ref{cond:bounded}), the first three cumulants of $T_n$ are given by
\beyn
\kappa_1(T_n)&=&\E(T_n)=0,\\*
\kappa_2(T_n)&=&\Var(T_n)=\frac{2n}{n-1}\E\!\left(h_{12}^2\right),\\*
\kappa_3(T_n)&=&\E\!\left(T_n^3\right)=\frac{1}{(n-1)^3}\Bigl[4n(n-1)
\E\!\left(h_{12}^3\right)+8n(n-1)(n-2)\E\!\left(h_{12}h_{13}h_{23}\right)\Bigr],
\eeyn
where $h_{ij}=H(\textbf{\text{X}}_{i}, \textbf{X}_j)$. Furthermore, as $n\to\infty$, we have $\Var(T_n)=2\E(h_{12}^2)[1+o(1)]$ and $\E(T_n^3)=8\E(h_{12}h_{13}h_{23})[1+o(1)]$.
\end{theorem}

For convenience, define
\bey\label{eq:M2-M3-definition}
M_2=\frac{1}{2}\Var(T_n),\qquad M_3=\frac{1}{8}\E\!\left(T_n^3\right).
\eey
Under the null hypothesis, the first three cumulants of $T_n$ are $\kappa_1(T_n)=0$, $\kappa_2(T_n)=2M_2$, and $\kappa_3(T_n)=8M_3$. The first three cumulants of $R$ are
$\kappa_1(R)=\beta_0+\beta_1d$,
$\kappa_2(R)=2\beta_1^2d$, and
$\kappa_3(R)=8\beta_1^3d$.
Matching the first three cumulants of $T_n$ and $R$ yields
$\beta_0+\beta_1d=0$, $\beta_1^2d=M_2$, and
$\beta_1^3d=M_3$.
Solving these equations gives
\bey\label{eq:chi-square-parameters}
\beta_0=-\frac{M_2^2}{M_3},\qquad \beta_1=\frac{M_3}{M_2},~~\text{and}~~ d=\frac{M_2^3}{M_3^2}.
\eey

Since $M_2$ and $M_3$ depend on the unknown joint probability measure $\Pi$, we replace them with the following unbiased estimators, respectively:
\bey\label{eq:M2-estimator}
\widehat{M}_2=\frac{n}{n-1}\binom{n}{2}^{-1}\sum_{1\leq i<j\leq n}h_{ij}^2,~~\text{and}~~
\eey
\bey\label{eq:M3-estimator}
\widehat{M}_3=\frac{n(n-2)}{(n-1)^2}\binom{n}{3}^{-1}\sum_{1\leq i<j<l\leq n}h_{ij}h_{il}h_{jl}+\frac{n}{2(n-1)^2}\binom{n}{2}^{-1}\sum_{1\leq i<j\leq n}h_{ij}^3.
\eey
Then the parameters $\beta_0$,  $\beta_1$, and $d$ can be respectively estimated by
\bey\label{hdbeta01.sec2}
\hat{\beta}_0=-\frac{\hat{M}_2^2}{\hat{M}_3},\qquad \hat{\beta}_1=\frac{\hat{M}_3}{\hat{M}_2},~~\text{and}~~ \hat{d}=\frac{\hat{M}_2^3}{\hat{M}_3^2}.
\eey
Thus, under the null hypothesis, we have $T_n\sim\hbeta_{0}+\hbeta_{1}\chi_{\hd}^2$ approximately.

Let ``$\stackrel{p}\longrightarrow$" denote the convergence in probability. The following theorem establishes the consistency of these estimators.
\begin{theorem}\label{thm:moment-consistency}
Assume that $\abs{K(\bx, \bx')}\leq B_K$ for all $\bx, \bx'\in\mathcal{X}$, with $B_K<\infty$. Under Conditions~(\ref{cond:null})-(\ref{cond:bounded}),
as $n\to\infty$, we have
$\widehat{M}_2 \stackrel{p}\longrightarrow M_2$ and $\widehat{M}_3\stackrel{p}\longrightarrow M_3$.
\end{theorem}

\subsection{Asymptotic power}\label{power.sec}\label{subsec:asymptotic-power}

In this subsection, we investigate the asymptotic power of the proposed test under the following local alternative hypothesis:
\bey\label{eq:local-alternative}
H_{1n}:\quad\bm\mu_\alpha=\bm\mu+n^{-\left(\frac{1}{2}-\Delta\right)}\bm h_\alpha,\quad\alpha=1,\ldots,k,
\eey
where $0<\Delta\leq\frac{1}{2}$ and $\bm\mu, \bm h_1,\ldots, \bm h_k\in\Hcal$ are constant elements satisfying
\bey\label{eq:local-separation}
0<\sum_{1\leq\alpha<\beta\leq k}\norm{\bm h_\alpha-\bm h_\beta}_{\Hcal}^2\leq B_{\bm h}<\infty
\eey
for some $B_{\bm h}<\infty$, and
\bey\label{eq:local-nondegeneracy}
\liminf_{n\to\infty}~\E\Big\{\Big[\sum_{1\leq\alpha<\beta\leq k}\big\langle(\phi(\textbf{X}_{1\alpha})-\bm\mu_\alpha)-(\phi(\textbf{X}_{1\beta})-\bm\mu_\beta),
\bm h_\alpha-\bm h_\beta\big\rangle_{\Hcal}\Big]^2\Big\}>0.
\eey
Condition~(\ref{eq:local-separation}) ensures that $\bm h_\alpha\neq \bm h_\beta$ for at least one pair $1\leq\alpha<\beta\leq k$, while Condition~(\ref{eq:local-nondegeneracy}) ensures that the following linear term (\ref{eq:local-linear-term}) is asymptotically nondegenerate.

Under $H_{1n}$, we can write $T_n$ as
\bey\label{eq:local-decomposition}
T_n=\widetilde{T}_n+2Q_n+n^{2\Delta}\sum_{1\leq\alpha<\beta\leq k}\norm{\bm h_\alpha-\bm h_\beta}_{\Hcal}^2,
\eey
where
\begin{equation}\label{eq:local-tilde-statistic}
\widetilde{T}_n=\frac{1}{n-1}\sum_{i\neq j}\sum_{1\leq\alpha<\beta\leq k}\Bigl\langle\big[\phi(\textbf{X}_{i\alpha})-\bm\mu_\alpha\big]-\big[\phi(\textbf{X}_{i\beta})-
\bm\mu_\beta\big],
\big[\phi(\textbf{X}_{j\alpha})-\bm\mu_\alpha\big]-\big[\phi(\textbf{X}_{j\beta})-
\bm\mu_\beta\big]\Bigr\rangle_{\Hcal},
\end{equation}
and
\bey\label{eq:local-linear-term}
Q_n=n^{-\left(\frac{1}{2}-\Delta\right)}\sum_{i=1}^{n}\sum_{1\leq\alpha<\beta\leq k}\Bigl\langle\big[\phi(\textbf{X}_{i\alpha})-\bm\mu_\alpha\big]-
\big[\phi(\textbf{X}_{i\beta})-\bm\mu_\beta\big], \bm h_\alpha-\bm h_\beta\Bigr\rangle_{\Hcal}.
\eey

First, we give the following results about the moments of $\widetilde{T}_n$ and $Q_n$. 
\begin{theorem}\label{thm:local-moments}
Assume that $\abs{K(\bx, \bx')}\leq B_K$ for all $\bx,\bx'\in\mathcal{X}$.
Under local alternative hypothesis $H_{1n}$, we have
$\E(\widetilde{T}_n)=\E(Q_n)=0$ and
\begin{align}
\Var(\widetilde{T}_n)
&=\frac{2n}{n-1}\E(T_{12}^2)
\leq256k^2(k-1)^2B_K^2<\infty,
\label{eq:local-tilde-variance}\\*
\Var(Q_n)
&\leq16n^{2\Delta}B_K
\left(\sum_{1\leq\alpha<\beta\leq k}
\norm{\bm h_\alpha-\bm h_\beta}_{\Hcal}\right)^2
\leq8n^{2\Delta}k(k-1)B_KB_{\bm h}<\infty.
\label{eq:Wi-variance-bound}
\end{align}
\end{theorem}

Under Theorem \ref{thm:local-moments}, we have the following theorem showing the root-$n$ consistency of $T_n$.
\begin{theorem}\label{thm:local-power}
Assume that $\abs{K(\bx, \bx')}\leq B_K$ for all $\bx,\bx'\in\mathcal{X}$. Then under local alternative
hypothesis $H_{1n}$, as $n\to\infty$, we have
\beyn	&&\text{(a)}\quad\frac{\widetilde{T}_n}{\sqrt{\Var(Q_n)}}\stackrel{p}\longrightarrow0;\qquad\text{(b)}\quad\frac{Q_n}{\sqrt{\Var(Q_n)}}\dto\mathcal{N}(0,1);\\
&&\text{and (c)}\quad\frac{T_n-n^{2\Delta}\displaystyle\sum_{1\leq\alpha<\beta\leq k}\norm{\bm h_\alpha-\bm h_\beta}_{\Hcal}^2}{2\sqrt{\Var(Q_n)}}\dto\mathcal{N}(0,1).
\eeyn
Further, for any given significance level $\varepsilon\in(0,1)$, let $C_\varepsilon$ denote the upper $100\varepsilon$ percentile of $T_n$ under the null hypothesis. Then
\beyn
P(T_n\geq C_\varepsilon)=\Phi\!\left(\frac{n^\Delta\displaystyle\sum_{1\leq\alpha<\beta\leq k}\norm{\bm h_\alpha-\bm h_\beta}_{\Hcal}^2}{2\sqrt{\Var(W_1)}}\right)[1+o(1)]\to1,
\eeyn
where $\Phi(\cdot)$ denotes the cumulative distribution function of $\mathcal{N}(0,1)$.
\end{theorem}

\subsection{Choice of the reproducing kernel and selection of its width}\label{subsec:kernel}
Implementing the proposed test $T_n$ requires selecting the reproducing kernel $K(\cdot,\cdot)$ and the bandwidth $\sigma^{2}$. For the reproducing kernel $K(\cdot,\cdot)$, \citep{shawe-taylor2004kernel} presented many useful kernels and their applications to various data types, including real numbers, vectors, graphs, sets, and text. The proposed test applies to many data types by choosing a suitable reproducing kernel. For illustration, we restrict the data type to $\mathds{R}^p$ or $L^2$ and use the following Gaussian radial basis function (RBF) kernel in the subsequent simulation studies and real data analysis: 
\bey\label{eq:simulation-gaussian-kernel}
K(\bx,\bx')=\exp\left\{-\frac{\norm{\bx-\bx'}^2}{2\sigma^{2}}\right\},~~\text{for}~~ \bx,\bx'\in \mathcal{X}.
\eey
The Gaussian RBF kernel is characteristic and bounded above by one, so it satisfies all the conditions imposed on $K(\cdot,\cdot)$ above.

In addition, when selecting the bandwidth $\sigma^{2}$, as in \citet{zhang2024testing}, note that if $\textbf{X}$ and $\textbf{X}'$ are Gaussian random elements, we have 
\beyn
\Var\!\big(\norm{\textbf{X}-\textbf{X}'}^2\big)=8\E\!\big[\left\langle \textbf{X}-\E(\textbf{X}),\textbf{X}'-\E(\textbf{X}')\right\rangle^2\big].
\eeyn
In \citet{zhang2024testing}, the kernel width is estimated using a pooled construction based on the $k$ independent samples. This pooling is not appropriate here because $\textbf{X}_{i1},\ldots,\textbf{X}_{ik}$ are dependent. However, for each fixed $\alpha=1,\ldots,k$, 
$\textbf{X}_{1\alpha},\ldots,\textbf{X}_{n\alpha}\iidsim P_\alpha$. We propose applying their estimator separately for $\alpha=1,\ldots,k$. Specifically, for each $\alpha=1,\ldots,k$, let $v=n-1$ and
$\overline{\textbf{X}}_\alpha=\frac{1}{n}\sum_{i=1}^{n}\textbf{X}_{i\alpha}$,
and define
\beyn
A_\alpha=\frac{1}{v}\sum_{i=1}^{n}
\norm{\textbf{X}_{i\alpha}-\overline{\textbf{X}}_\alpha}^2,~\text{and}~
B_\alpha=\frac{1}{v^2}\sum_{i=1}^{n}\sum_{j=1}^{n}
\left\langle \textbf{X}_{i\alpha}-\overline{\textbf{X}}_\alpha,
\textbf{X}_{j\alpha}-\overline{\textbf{X}}_\alpha\right\rangle^2.
\eeyn
Following \citet{zhang2024testing},
\beyn
\widehat{\E}\!\left[\left\langle \textbf{X}_{i\alpha}-\E(\textbf{X}_{i\alpha}),
\textbf{X}_{j\alpha}-\E(\textbf{X}_{j\alpha})\right\rangle^2\right]=
\frac{v^2\left(B_\alpha-A_\alpha^2/v\right)}{(v-1)(v+2)},\qquad i\neq j.
\eeyn
The resulting kernel width is
\beyn
\widehat{\sigma}_{\alpha}^{\,2}=\left[\frac{2v^2\left(B_\alpha-A_\alpha^2/v\right)}{(v-1)(v+2)}\right]^{1/2},\qquad\alpha=1,\ldots,k.
\eeyn
Lastly, we use the average of these $k$ values as the estimator of the kernel width ${\sigma}^{2}$:
\bey\label{eq:group-average-bandwidth}
\widehat{\sigma}^{\,2}=\frac{1}{k}\sum_{\alpha=1}^{k}\widehat{\sigma}_{\alpha}^{\,2}.
\eey

\section{Simulation Studies}\label{simu.sec}
For ease of presentation, we denote the proposed test by $T_{\mathrm{M}}$ and the test of \citet{zhang2024testing} by $T_{\mathrm{ZGZ}}$. We compare the two tests in terms of size control and power across various settings. Throughout the simulation studies, we implement the proposed test with the Gaussian RBF kernel, selecting the kernel width using the procedure described in the preceding subsection. For each simulation setting, we conduct $2000$ Monte Carlo replications, and all tests are performed at the nominal $5\%$ significance level. The empirical size and power are computed as the proportions of rejections under the null and alternative models, respectively.

\subsection{Simulation 1}

In this simulation, we consider $k=2$ samples generated from a Gaussian copula model, specified as follows: 
\beyn
\textbf{X}_{i\alpha}=\bGamma \bE_{i\alpha}, i=1,\ldots,n, \alpha=1,2,
\eeyn
where $\bGamma\bGamma^{\top}
=\bSigma_\rho\big/\sqrt{\tr(\bSigma_\rho^2)}$, $\bSigma = (\sigma_{st})_{s,t=1}^p$, and $\sigma_{st} = \rho^{|s-t|}$. The items $\bE_{i\alpha}$ are generated as $\bE_{i\alpha}=(E_{i\alpha 1},\ldots,E_{i\alpha p})^{\top}$, where $E_{i\alpha r}=F_\alpha^{-1}\!\left\{\Phi(Z_{i\alpha r})\right\}, i=1,\ldots,n, \alpha=1,2, r=1,\ldots,p$, and
\beyn
\begin{pmatrix}Z_{i1r}\\Z_{i2r}\end{pmatrix}\stackrel{i.i.d}\sim\mathcal{N}_2\left[\begin{pmatrix}0
\\0\end{pmatrix},\begin{pmatrix}1&\eta\\\eta&1\end{pmatrix}\right],
\eeyn
where $\Phi(\cdot)$ is the standard normal distribution function and $F_\alpha(\cdot)$ is the distribution function of the coordinate of $\bE_{i\alpha}$. Under the null hypothesis, both marginal distributions are standard normal: $F_1(\cdot) = F_2(\cdot) = \Phi(\cdot)$. Under the alternative hypothesis, $F_1(\cdot)$ remains $\Phi(\cdot)$, while $F_2(\cdot)$ is the distribution function of the scaled t-variable \(t_4/\sqrt{2}\), where \(t_4\) denotes a t-distribution with 4 degrees of freedom. We consider two parameters that control different layers of dependence. The parameter $\rho$ governs the serial correlation among coordinates within each component, taking values $0.1$, $0.5$ and $0.9$ to represent weak, moderate and strong dependence, respectively. The parameter $\eta$ controls the dependence between the two matched components $\mathbf{X}_{i1}$ and $\mathbf{X}_{i2}$, and is set to $0, 0.1, 0.5$, or $0.9$, corresponding to independent, weak, moderate, and strong correlation cases. Finally, we examine sample sizes $n = 30, 60$, or $90$ and dimensions $p = 100, 500$, or $1000$.


The empirical sizes and powers of the two tests are presented in Tables~\ref{tab:sim1-size} and~\ref{tab:sim1-power}, respectively. From Table~\ref{tab:sim1-size}, we see that when $\eta=0$, both tests maintain satisfactory size control across the simulation settings. When $\eta>0$, $T_{\mathrm{M}}$ continues to keep its empirical size close to the nominal level, whereas $T_{\mathrm{ZGZ}}$ becomes increasingly conservative. Even under the weak dependence setting $\eta=0.1$, the empirical size of $T_{\mathrm{ZGZ}}$ decreases substantially as $p$ increases and is almost always zero when $\eta=0.5$ or $0.9$. These results show that $T_{\mathrm{ZGZ}}$, which is constructed for independent samples, is severely conservative in the presence of within-pair dependence. From Table~\ref{tab:sim1-power}, the two tests have comparable power when $\eta=0$, with $T_{\mathrm{ZGZ}}$ slightly more powerful in most cases. When $\eta>0$, $T_{\mathrm{M}}$ is substantially more powerful, and its power generally increases with $n$, $p$, and $\eta$ but decreases as $\rho$ increases. In contrast, the power of $T_{\mathrm{ZGZ}}$ decreases sharply with $\eta$ and is nearly zero under moderate or strong dependence.

\begin{table}[!htbp]
\linespread{1}
\footnotesize
\centering
\renewcommand{\arraystretch}{1.35}
\begin{threeparttable}
\caption{\textit{Empirical sizes of the tests in Simulation 1.}}\label{tab:sim1-size}
\setlength{\tabcolsep}{6pt}
\begin{tabular*}{\textwidth}{@{\extracolsep{\fill}}cccccccccc@{}}
\hline\hline
\multirow{2}{*}{$p$} & \multirow{2}{*}{$n$} & \multicolumn{2}{c}{$\eta=0$} & \multicolumn{2}{c}{$\eta=0.1$} & \multicolumn{2}{c}{$\eta=0.5$} & \multicolumn{2}{c}{$\eta=0.9$}\\
\cline{3-4}\cline{5-6}\cline{7-8}\cline{9-10}
& & $T_{\mathrm{M}}$ & $T_{\mathrm{ZGZ}}$ & $T_{\mathrm{M}}$ & $T_{\mathrm{ZGZ}}$ & $T_{\mathrm{M}}$ & $T_{\mathrm{ZGZ}}$ & $T_{\mathrm{M}}$ & $T_{\mathrm{ZGZ}}$\\
\hline
\multicolumn{10}{c}{$\rho=0.1$}\\
\hline
\multirow{3}{*}{100} 
& 30 & 0.0455 & 0.0500 & 0.0450 & 0.0080 & 0.0465 & 0.0000 & 0.0585 & 0.0000\\
& 60 & 0.0410 & 0.0450 & 0.0580 & 0.0090 & 0.0555 & 0.0000 & 0.0500 & 0.0000\\
& 90 & 0.0420 & 0.0430 & 0.0505 & 0.0115 & 0.0520 & 0.0000 & 0.0540 & 0.0000\\
\multirow{3}{*}{500} 
& 30 & 0.0485 & 0.0505 & 0.0550 & 0.0000 & 0.0555 & 0.0000 & 0.0510 & 0.0000\\
& 60 & 0.0470 & 0.0455 & 0.0495 & 0.0000 & 0.0455 & 0.0000 & 0.0465 & 0.0000\\
& 90 & 0.0485 & 0.0500 & 0.0420 & 0.0000 & 0.0425 & 0.0000 & 0.0410 & 0.0000\\
\multirow{3}{*}{1000} 
& 30 & 0.0585 & 0.0520 & 0.0610 & 0.0000 & 0.0535 & 0.0000 & 0.0555 & 0.0000\\
& 60 & 0.0475 & 0.0455 & 0.0490 & 0.0000 & 0.0525 & 0.0000 & 0.0525 & 0.0000\\
& 90 & 0.0585 & 0.0560 & 0.0460 & 0.0000 & 0.0400 & 0.0000 & 0.0440 & 0.0000\\
\hline
\multicolumn{10}{c}{$\rho=0.5$}\\
\hline
\multirow{3}{*}{100} 
& 30 & 0.0460 & 0.0485 & 0.0570 & 0.0140 & 0.0530 & 0.0000 & 0.0510 & 0.0000\\
& 60 & 0.0485 & 0.0505 & 0.0615 & 0.0160 & 0.0575 & 0.0000 & 0.0525 & 0.0000\\
& 90 & 0.0475 & 0.0475 & 0.0525 & 0.0155 & 0.0555 & 0.0000 & 0.0585 & 0.0000\\
\multirow{3}{*}{500} 
& 30 & 0.0535 & 0.0610 & 0.0530 & 0.0005 & 0.0530 & 0.0000 & 0.0580 & 0.0000\\
& 60 & 0.0535 & 0.0535 & 0.0570 & 0.0005 & 0.0555 & 0.0000 & 0.0530 & 0.0000\\
& 90 & 0.0505 & 0.0495 & 0.0465 & 0.0005 & 0.0525 & 0.0000 & 0.0540 & 0.0000\\
\multirow{3}{*}{1000} 
& 30 & 0.0540 & 0.0520 & 0.0450 & 0.0000 & 0.0485 & 0.0000 & 0.0490 & 0.0000\\
& 60 & 0.0580 & 0.0580 & 0.0465 & 0.0000 & 0.0490 & 0.0000 & 0.0460 & 0.0000\\
& 90 & 0.0525 & 0.0515 & 0.0450 & 0.0000 & 0.0395 & 0.0000 & 0.0445 & 0.0000\\
\hline
\multicolumn{10}{c}{$\rho=0.9$}\\
\hline
\multirow{3}{*}{100} 
& 30 & 0.0590 & 0.0615 & 0.0525 & 0.0325 & 0.0470 & 0.0000 & 0.0470 & 0.0000\\
& 60 & 0.0525 & 0.0540 & 0.0575 & 0.0320 & 0.0565 & 0.0000 & 0.0560 & 0.0000\\
& 90 & 0.0540 & 0.0585 & 0.0590 & 0.0375 & 0.0545 & 0.0000 & 0.0570 & 0.0000\\
\multirow{3}{*}{500} 
& 30 & 0.0520 & 0.0530 & 0.0480 & 0.0180 & 0.0490 & 0.0000 & 0.0500 & 0.0000\\
& 60 & 0.0455 & 0.0470 & 0.0550 & 0.0150 & 0.0545 & 0.0000 & 0.0515 & 0.0000\\
& 90 & 0.0450 & 0.0455 & 0.0545 & 0.0155 & 0.0510 & 0.0000 & 0.0520 & 0.0000\\
\multirow{3}{*}{1000} 
& 30 & 0.0485 & 0.0485 & 0.0495 & 0.0050 & 0.0490 & 0.0000 & 0.0435 & 0.0000\\
& 60 & 0.0565 & 0.0595 & 0.0435 & 0.0080 & 0.0450 & 0.0000 & 0.0440 & 0.0000\\
& 90 & 0.0455 & 0.0485 & 0.0535 & 0.0070 & 0.0490 & 0.0000 & 0.0480 & 0.0000\\
\hline\hline
\end{tabular*}
\begin{tablenotes}[flushleft]
\item Note: $T_{\mathrm{M}}$ denotes the proposed test in this paper, whereas $T_{\mathrm{ZGZ}}$ denotes the test proposed by \citet{zhang2024testing}.
\end{tablenotes}
\end{threeparttable}
\end{table}

\begin{table}[!htbp]
\linespread{1}
\footnotesize
\centering
\renewcommand{\arraystretch}{1.35}
\begin{threeparttable}
\caption{\textit{Empirical powers of the tests in Simulation 1.}}\label{tab:sim1-power}
\setlength{\tabcolsep}{4pt}
\begin{tabular*}{\textwidth}{@{\extracolsep{\fill}}cccccccccc@{}}
\hline\hline
\multirow{2}{*}{$p$} & \multirow{2}{*}{$n$} & \multicolumn{2}{c}{$\eta=0$} & \multicolumn{2}{c}{$\eta=0.1$} & \multicolumn{2}{c}{$\eta=0.5$} & \multicolumn{2}{c}{$\eta=0.9$}\\
\cline{3-4}\cline{5-6}\cline{7-8}\cline{9-10}
& & $T_{\mathrm{M}}$ & $T_{\mathrm{ZGZ}}$ & $T_{\mathrm{M}}$ & $T_{\mathrm{ZGZ}}$ & $T_{\mathrm{M}}$ & $T_{\mathrm{ZGZ}}$ & $T_{\mathrm{M}}$ & $T_{\mathrm{ZGZ}}$\\
\hline
\multicolumn{10}{c}{$\rho=0.1$}\\
\hline
\multirow{3}{*}{100} 
& 30 & 0.1890 & 0.2090 & 0.1990 & 0.1135 & 0.2730 & 0.0000 & 0.5985 & 0.0000\\
& 60 & 0.3930 & 0.4055 & 0.4130 & 0.2800 & 0.5315 & 0.0000 & 0.9015 & 0.0000\\
& 90 & 0.6055 & 0.6160 & 0.5965 & 0.4640 & 0.7430 & 0.0000 & 0.9790 & 0.0000\\
\multirow{3}{*}{500} 
& 30 & 0.2510 & 0.2845 & 0.2735 & 0.0625 & 0.3445 & 0.0000 & 0.6155 & 0.0000\\
& 60 & 0.5585 & 0.5775 & 0.5915 & 0.2535 & 0.6970 & 0.0000 & 0.9315 & 0.0000\\
& 90 & 0.7660 & 0.7790 & 0.7970 & 0.4980 & 0.8815 & 0.0000 & 0.9920 & 0.0000\\
\multirow{3}{*}{1000} 
& 30 & 0.3045 & 0.3420 & 0.3110 & 0.0195 & 0.3865 & 0.0000 & 0.6295 & 0.0000\\
& 60 & 0.6200 & 0.6460 & 0.6230 & 0.1160 & 0.7155 & 0.0000 & 0.9375 & 0.0000\\
& 90 & 0.8320 & 0.8490 & 0.8335 & 0.3240 & 0.9065 & 0.0000 & 0.9910 & 0.0000\\
\hline
\multicolumn{10}{c}{$\rho=0.5$}\\
\hline
\multirow{3}{*}{100} 
& 30 & 0.1145 & 0.1205 & 0.1320 & 0.0625 & 0.1690 & 0.0000 & 0.3975 & 0.0000\\
& 60 & 0.1975 & 0.2075 & 0.2145 & 0.1290 & 0.3015 & 0.0000 & 0.7120 & 0.0000\\
& 90 & 0.3310 & 0.3430 & 0.3370 & 0.2265 & 0.4535 & 0.0000 & 0.8805 & 0.0000\\
\multirow{3}{*}{500} 
& 30 & 0.1405 & 0.1570 & 0.1670 & 0.0360 & 0.2150 & 0.0000 & 0.4305 & 0.0000\\
& 60 & 0.3130 & 0.3250 & 0.3415 & 0.1095 & 0.4310 & 0.0000 & 0.7680 & 0.0000\\
& 90 & 0.4580 & 0.4735 & 0.5035 & 0.2355 & 0.6150 & 0.0000 & 0.9260 & 0.0000\\
\multirow{3}{*}{1000} 
& 30 & 0.1735 & 0.1860 & 0.1900 & 0.0125 & 0.2335 & 0.0000 & 0.4520 & 0.0000\\
& 60 & 0.3530 & 0.3745 & 0.3660 & 0.0620 & 0.4625 & 0.0000 & 0.7795 & 0.0000\\
& 90 & 0.5425 & 0.5560 & 0.5490 & 0.1535 & 0.6745 & 0.0000 & 0.9365 & 0.0000\\
\hline
\multicolumn{10}{c}{$\rho=0.9$}\\
\hline
\multirow{3}{*}{100} 
& 30 & 0.0545 & 0.0595 & 0.0590 & 0.0340 & 0.0545 & 0.0000 & 0.0775 & 0.0000\\
& 60 & 0.0580 & 0.0580 & 0.0610 & 0.0390 & 0.0615 & 0.0000 & 0.1060 & 0.0000\\
& 90 & 0.0650 & 0.0675 & 0.0640 & 0.0435 & 0.0725 & 0.0000 & 0.1555 & 0.0000\\
\multirow{3}{*}{500} 
& 30 & 0.0570 & 0.0620 & 0.0535 & 0.0210 & 0.0625 & 0.0000 & 0.0805 & 0.0000\\
& 60 & 0.0570 & 0.0585 & 0.0700 & 0.0225 & 0.0745 & 0.0000 & 0.1165 & 0.0000\\
& 90 & 0.0585 & 0.0630 & 0.0785 & 0.0235 & 0.0850 & 0.0000 & 0.1680 & 0.0000\\
\multirow{3}{*}{1000} 
& 30 & 0.0555 & 0.0575 & 0.0580 & 0.0105 & 0.0565 & 0.0000 & 0.0850 & 0.0000\\
& 60 & 0.0710 & 0.0695 & 0.0720 & 0.0145 & 0.0755 & 0.0000 & 0.1400 & 0.0000\\
& 90 & 0.0705 & 0.0740 & 0.0765 & 0.0165 & 0.0905 & 0.0000 & 0.1805 & 0.0000\\
\hline\hline
\end{tabular*}
\begin{tablenotes}[flushleft]
\item Note: $T_{\mathrm{M}}$ denotes the proposed test in this paper, whereas $T_{\mathrm{ZGZ}}$ denotes the test proposed by \citet{zhang2024testing}.
\end{tablenotes}
\end{threeparttable}
\end{table}

\subsection{Simulation 2}

This simulation considers $k=3$ samples generated from a Gaussian copula model, specified as follows:
\beyn
\bX_{i1}=\bGamma\bE_{i1}+\omega_1\bmu,\quad
\bX_{i2}=\sqrt{1+\omega_2}\bGamma\bE_{i2},\quad
\bX_{i3}=\bGamma\bE_{i3},\quad \isep,
\eeyn
where $\bGamma$ is defined as in Simulation 1 and $\bmu=(1,2,\ldots,p)^{\T}/\sqrt{\sum_{r=1}^p r^2}$. The parameters $\omega_1$ and $\omega_2$ control the location difference of the first sample and the scale difference of the second sample. The items $\bE_{i\alpha}$ are generated as $\bE_{i\alpha}=(E_{i\alpha 1},\ldots,E_{i\alpha p})^{\T}$, where $E_{i\alpha r}=F_\alpha^{-1}\!\left\{\Phi(Z_{i\alpha r})\right\}, \isep, \alpha=1,2,3, \rsep$, and
\beyn
\begin{pmatrix}Z_{i1r}\\Z_{i2r}\\Z_{i3r}\end{pmatrix}\iidsim\N_3\left[\begin{pmatrix}0\\0\\0\end{pmatrix},\begin{pmatrix}1&\eta&\eta\\\eta&1&\eta\\\eta&\eta&1\end{pmatrix}\right].
\eeyn
Under the null hypothesis, all three marginal distributions are standard normal: $F_1(\cdot)=F_2(\cdot)=F_3(\cdot)=\Phi(\cdot)$, and $\omega_1=\omega_2=0$. Under the alternative hypothesis, $F_1(\cdot)$, $F_2(\cdot)$, and $F_3(\cdot)$ are the distribution functions of the scaled t-variable \(t_4/\sqrt{2}\), $U(-\sqrt{3},\sqrt{3})$, and $\N(0,1)$, respectively, where $U(-\sqrt{3},\sqrt{3})$ denotes the uniform distribution on the interval $(-\sqrt{3},\sqrt{3})$. We set $\omega_1=0.08$ and $\omega_2=0.06$. The other parameters are the same as in Simulation 1.

The empirical sizes and powers of the two tests are reported in Tables~\ref{tab:sim2-size} and~\ref{tab:sim2-power}, respectively. As in Simulation 1, both tests perform well when $\eta=0$. When $\eta>0$, $T_{\mathrm{M}}$ maintains satisfactory size control and is more powerful than $T_{\mathrm{ZGZ}}$. In particular, both the empirical size and power of $T_{\mathrm{ZGZ}}$ are zero when $\eta=0.5$ or $0.9$. Compared with Simulation 1, $T_{\mathrm{M}}$ has substantially higher power under the present alternative, which involves differences in distributional shape, location, and scale. Its empirical power is close to one in many settings with $\rho=0.1$ or $0.5$, and even in some settings with $\rho=0.9$.

\begin{table}[!htbp]
\linespread{1}
\footnotesize
\centering
\renewcommand{\arraystretch}{1.35}
\begin{threeparttable}
\caption{\textit{Empirical sizes of the tests in Simulation 2.}}\label{tab:sim2-size}
\setlength{\tabcolsep}{4pt}
\begin{tabular*}{\textwidth}{@{\extracolsep{\fill}}cccccccccc@{}}
\hline\hline
\multirow{2}{*}{$p$} & \multirow{2}{*}{$n$} & \multicolumn{2}{c}{$\eta=0$} & \multicolumn{2}{c}{$\eta=0.1$} & \multicolumn{2}{c}{$\eta=0.5$} & \multicolumn{2}{c}{$\eta=0.9$}\\
\cline{3-4}\cline{5-6}\cline{7-8}\cline{9-10}
& & $T_{\mathrm{M}}$ & $T_{\mathrm{ZGZ}}$ & $T_{\mathrm{M}}$ & $T_{\mathrm{ZGZ}}$ & $T_{\mathrm{M}}$ & $T_{\mathrm{ZGZ}}$ & $T_{\mathrm{M}}$ & $T_{\mathrm{ZGZ}}$\\
\hline
\multicolumn{10}{c}{$\rho=0.1$}\\
\hline
\multirow{3}{*}{100} 
& 30 & 0.0375 & 0.0465 & 0.0440 & 0.0050 & 0.0455 & 0.0000 & 0.0510 & 0.0000\\
& 60 & 0.0450 & 0.0465 & 0.0525 & 0.0025 & 0.0470 & 0.0000 & 0.0495 & 0.0000\\
& 90 & 0.0525 & 0.0530 & 0.0530 & 0.0075 & 0.0525 & 0.0000 & 0.0495 & 0.0000\\
\multirow{3}{*}{500} 
& 30 & 0.0485 & 0.0520 & 0.0405 & 0.0000 & 0.0405 & 0.0000 & 0.0530 & 0.0000\\
& 60 & 0.0475 & 0.0480 & 0.0435 & 0.0000 & 0.0465 & 0.0000 & 0.0575 & 0.0000\\
& 90 & 0.0475 & 0.0500 & 0.0480 & 0.0000 & 0.0425 & 0.0000 & 0.0495 & 0.0000\\
\multirow{3}{*}{1000} 
& 30 & 0.0460 & 0.0505 & 0.0460 & 0.0000 & 0.0540 & 0.0000 & 0.0635 & 0.0000\\
& 60 & 0.0500 & 0.0565 & 0.0415 & 0.0000 & 0.0460 & 0.0000 & 0.0440 & 0.0000\\
& 90 & 0.0435 & 0.0460 & 0.0385 & 0.0000 & 0.0455 & 0.0000 & 0.0440 & 0.0000\\
\hline
\multicolumn{10}{c}{$\rho=0.5$}\\
\hline
\multirow{3}{*}{100} 
& 30 & 0.0430 & 0.0475 & 0.0375 & 0.0055 & 0.0460 & 0.0000 & 0.0360 & 0.0000\\
& 60 & 0.0530 & 0.0575 & 0.0440 & 0.0060 & 0.0495 & 0.0000 & 0.0445 & 0.0000\\
& 90 & 0.0540 & 0.0550 & 0.0605 & 0.0085 & 0.0480 & 0.0000 & 0.0510 & 0.0000\\
\multirow{3}{*}{500} 
& 30 & 0.0480 & 0.0555 & 0.0440 & 0.0000 & 0.0425 & 0.0000 & 0.0575 & 0.0000\\
& 60 & 0.0470 & 0.0500 & 0.0430 & 0.0000 & 0.0470 & 0.0000 & 0.0460 & 0.0000\\
& 90 & 0.0420 & 0.0440 & 0.0440 & 0.0000 & 0.0430 & 0.0000 & 0.0395 & 0.0000\\
\multirow{3}{*}{1000} 
& 30 & 0.0360 & 0.0405 & 0.0405 & 0.0000 & 0.0540 & 0.0000 & 0.0600 & 0.0000\\
& 60 & 0.0405 & 0.0435 & 0.0415 & 0.0000 & 0.0450 & 0.0000 & 0.0430 & 0.0000\\
& 90 & 0.0420 & 0.0430 & 0.0430 & 0.0000 & 0.0445 & 0.0000 & 0.0435 & 0.0000\\
\hline
\multicolumn{10}{c}{$\rho=0.9$}\\
\hline
\multirow{3}{*}{100} 
& 30 & 0.0545 & 0.0590 & 0.0520 & 0.0245 & 0.0435 & 0.0000 & 0.0465 & 0.0000\\
& 60 & 0.0515 & 0.0535 & 0.0540 & 0.0210 & 0.0555 & 0.0000 & 0.0515 & 0.0000\\
& 90 & 0.0595 & 0.0605 & 0.0555 & 0.0280 & 0.0515 & 0.0000 & 0.0495 & 0.0000\\
\multirow{3}{*}{500} 
& 30 & 0.0440 & 0.0465 & 0.0400 & 0.0055 & 0.0470 & 0.0000 & 0.0470 & 0.0000\\
& 60 & 0.0500 & 0.0545 & 0.0445 & 0.0095 & 0.0480 & 0.0000 & 0.0540 & 0.0000\\
& 90 & 0.0520 & 0.0495 & 0.0450 & 0.0060 & 0.0455 & 0.0000 & 0.0460 & 0.0000\\
\multirow{3}{*}{1000} 
& 30 & 0.0460 & 0.0520 & 0.0350 & 0.0080 & 0.0465 & 0.0000 & 0.0465 & 0.0000\\
& 60 & 0.0425 & 0.0450 & 0.0485 & 0.0050 & 0.0525 & 0.0000 & 0.0460 & 0.0000\\
& 90 & 0.0450 & 0.0450 & 0.0450 & 0.0015 & 0.0395 & 0.0000 & 0.0425 & 0.0000\\
\hline\hline
\end{tabular*}
\begin{tablenotes}[flushleft]
\item Note: $T_{\mathrm{M}}$ denotes the proposed test in this paper, whereas $T_{\mathrm{ZGZ}}$ denotes the test proposed by \citet{zhang2024testing}.
\end{tablenotes}
\end{threeparttable}
\end{table}

\begin{table}[!htbp]
\linespread{1}
\footnotesize
\centering
\renewcommand{\arraystretch}{1.35}
\begin{threeparttable}
\caption{\textit{Empirical powers of the tests in Simulation 2.}}\label{tab:sim2-power}
\setlength{\tabcolsep}{4pt}
\begin{tabular*}{\textwidth}{@{\extracolsep{\fill}}cccccccccc@{}}
\hline\hline
\multirow{2}{*}{$p$} & \multirow{2}{*}{$n$} & \multicolumn{2}{c}{$\eta=0$} & \multicolumn{2}{c}{$\eta=0.1$} & \multicolumn{2}{c}{$\eta=0.5$} & \multicolumn{2}{c}{$\eta=0.9$}\\
\cline{3-4}\cline{5-6}\cline{7-8}\cline{9-10}
& & $T_{\mathrm{M}}$ & $T_{\mathrm{ZGZ}}$ & $T_{\mathrm{M}}$ & $T_{\mathrm{ZGZ}}$ & $T_{\mathrm{M}}$ & $T_{\mathrm{ZGZ}}$ & $T_{\mathrm{M}}$ & $T_{\mathrm{ZGZ}}$\\
\hline
\multicolumn{10}{c}{$\rho=0.1$}\\
\hline
\multirow{3}{*}{100} 
& 30 & 0.4970 & 0.5610 & 0.5310 & 0.3320 & 0.6765 & 0.0000 & 0.9235 & 0.0000\\
& 60 & 0.8925 & 0.9085 & 0.9065 & 0.7870 & 0.9715 & 0.0000 & 0.9990 & 0.0000\\
& 90 & 0.9885 & 0.9915 & 0.9900 & 0.9685 & 0.9985 & 0.0000 & 1.0000 & 0.0000\\
\multirow{3}{*}{500} 
& 30 & 0.8565 & 0.9005 & 0.8720 & 0.3830 & 0.9515 & 0.0000 & 0.9955 & 0.0000\\
& 60 & 0.9980 & 0.9985 & 0.9995 & 0.9510 & 1.0000 & 0.0000 & 1.0000 & 0.0000\\
& 90 & 1.0000 & 1.0000 & 1.0000 & 1.0000 & 1.0000 & 0.0000 & 1.0000 & 0.0000\\
\multirow{3}{*}{1000} 
& 30 & 0.9665 & 0.9780 & 0.9675 & 0.2325 & 0.9920 & 0.0000 & 0.9995 & 0.0000\\
& 60 & 1.0000 & 1.0000 & 1.0000 & 0.9430 & 0.9995 & 0.0000 & 1.0000 & 0.0000\\
& 90 & 1.0000 & 1.0000 & 1.0000 & 1.0000 & 1.0000 & 0.0000 & 1.0000 & 0.0000\\
\hline
\multicolumn{10}{c}{$\rho=0.5$}\\
\hline
\multirow{3}{*}{100} 
& 30 & 0.2815 & 0.3160 & 0.2995 & 0.1515 & 0.4245 & 0.0000 & 0.8030 & 0.0000\\
& 60 & 0.6245 & 0.6530 & 0.6485 & 0.4530 & 0.8175 & 0.0000 & 0.9885 & 0.0000\\
& 90 & 0.8480 & 0.8585 & 0.8710 & 0.7335 & 0.9625 & 0.0000 & 0.9990 & 0.0000\\
\multirow{3}{*}{500} 
& 30 & 0.6260 & 0.6770 & 0.6595 & 0.2110 & 0.8070 & 0.0000 & 0.9700 & 0.0000\\
& 60 & 0.9590 & 0.9655 & 0.9715 & 0.7490 & 0.9935 & 0.0000 & 1.0000 & 0.0000\\
& 90 & 0.9970 & 0.9970 & 0.9995 & 0.9735 & 1.0000 & 0.0000 & 1.0000 & 0.0000\\
\multirow{3}{*}{1000} 
& 30 & 0.8450 & 0.8725 & 0.8555 & 0.1615 & 0.9455 & 0.0000 & 0.9980 & 0.0000\\
& 60 & 0.9990 & 0.9995 & 0.9995 & 0.8165 & 0.9995 & 0.0000 & 1.0000 & 0.0000\\
& 90 & 1.0000 & 1.0000 & 1.0000 & 0.9950 & 0.9995 & 0.0000 & 1.0000 & 0.0000\\
\hline
\multicolumn{10}{c}{$\rho=0.9$}\\
\hline
\multirow{3}{*}{100} 
& 30 & 0.0750 & 0.0810 & 0.0815 & 0.0455 & 0.0990 & 0.0000 & 0.2165 & 0.0000\\
& 60 & 0.1180 & 0.1170 & 0.1170 & 0.0650 & 0.1630 & 0.0000 & 0.4510 & 0.0000\\
& 90 & 0.1620 & 0.1675 & 0.1520 & 0.0880 & 0.2285 & 0.0000 & 0.6475 & 0.0000\\
\multirow{3}{*}{500} 
& 30 & 0.1095 & 0.1240 & 0.1090 & 0.0325 & 0.1635 & 0.0000 & 0.4325 & 0.0000\\
& 60 & 0.1990 & 0.2050 & 0.2175 & 0.0745 & 0.3405 & 0.0000 & 0.7855 & 0.0000\\
& 90 & 0.3045 & 0.3190 & 0.3355 & 0.1490 & 0.5265 & 0.0000 & 0.9435 & 0.0000\\
\multirow{3}{*}{1000} 
& 30 & 0.1545 & 0.1760 & 0.1515 & 0.0340 & 0.2490 & 0.0000 & 0.6545 & 0.0000\\
& 60 & 0.3515 & 0.3575 & 0.3505 & 0.1055 & 0.5485 & 0.0000 & 0.9435 & 0.0000\\
& 90 & 0.5490 & 0.5550 & 0.5695 & 0.2515 & 0.7680 & 0.0000 & 0.9950 & 0.0000\\
\hline\hline
\end{tabular*}
\begin{tablenotes}[flushleft]
\item Note: $T_{\mathrm{M}}$ denotes the proposed test in this paper, whereas $T_{\mathrm{ZGZ}}$ denotes the test proposed by \citet{zhang2024testing}.
\end{tablenotes}
\end{threeparttable}
\end{table}

\section{Real Data Example}\label{appl.sec}

In this section, we illustrate the proposed test by applying it to the EEG Motor Movement/Imagery Dataset \citep{SchalkEtAl2009}. The dataset is available at {\urlstyle{same}\url{https://physionet.org/content/eegmmidb/1.0.0/}}. It was collected for brain-computer interface (BCI) research aimed at identifying motor intentions from brain activity. The dataset includes two task types: motor execution (ME) and motor imagery (MI). The former involves the actual execution of a movement, whereas the latter involves imagining a movement without physically performing it. Electroencephalography (EEG) is a widely used noninvasive technique for recording brain activity in BCI studies. The dataset comprises 64-channel EEG recordings from 109 subjects. For each subject, fourteen experimental runs were conducted, including two baseline recordings (one with eyes open and the other with eyes closed) and the following four tasks, each repeated three times:
\begin{enumerate}
\item A target appears on the left or right side of the screen. The subject opens and closes the corresponding fist until the target disappears, then relaxes.

\item A target appears on the left or right side of the screen. The subject imagines opening and closing the corresponding fist until the target disappears, then relaxes.

\item A target appears at the top or bottom of the screen. The subject opens and closes both fists (if the target is at the top) or both feet (if the target is at the bottom) until the target disappears, then relaxes.

\item A target appears at the top or bottom of the screen. The subject imagines opening and closing both fists (if the target is at the top) or both feet (if the target is at the bottom) until the target disappears, then relaxes.
\end{enumerate}

All subjects' EEG recordings were obtained from 64 electrodes placed according to the international 10--10 system. Following \citet{qiu2026global}, we consider EEG recordings from six brain regions: prefrontal (Fp), frontal (F), central (C), parietal (P), occipital (O), and temporal (T). The Fp region contains Fp1 and Fp2; the F region contains F7, F5, F3, F1, F2, F4, F6, and F8; the C region contains C5, C3, C1, C2, C4, and C6; the P region contains P7, P5, P3, P1, P2, P4, P6, and P8; the O region contains O1 and O2; and the T region contains T7, T8, T9, and T10. Further details about the dataset and electrode locations can be found in \citet{qiu2026global}.

We are interested in whether EEG recordings in the six brain regions above follow the same distribution when subjects perform ME and the corresponding MI tasks. Using the same dataset, \citet{qiu2026global} tested the equality of the mean vector functions of EEG recording curves between ME and MI. They considered two comparisons: Task 1 versus Task 2 for movements of the left and right fists, and Task 3 versus Task 4 for movements of both fists and both feet. Their testing results are presented in Table 4 of their paper, without further distinguishing between movement types within each task. In contrast, we consider each type of movement separately and make the following four comparisons:
\begin{enumerate}
\item Actual left-fist movements in Task 1 versus imagined left-fist movements in Task 2.

\item Actual right-fist movements in Task 1 versus imagined right-fist movements in Task 2.

\item Actual movements of both fists in Task 3 versus imagined movements of both fists in Task 4.

\item Actual movements of both feet in Task 3 versus imagined movements of both feet in Task 4.
\end{enumerate}
In each comparison, the two EEG samples are obtained from the same subjects; hence, the EEG recordings under ME and MI from the same subject may be correlated. For each of the four comparisons above, we apply the proposed test to the six brain regions separately. Each test involves two repeated samples from 109 subjects; that is, $k=2$ and $n=109$.

For each subject and brain region, the EEG signals were organized into a matrix with electrodes as rows and time points as columns. Although the observations in the simulation studies were represented as vectors, the proposed method can be applied directly to the EEG matrices. Let $\norm{\cdot}_{F}$ and $\langle\cdot,\cdot\rangle_{F}$ denote the Frobenius norm and inner product. For any two matrices $A$ and $B$, $\norm{A-B}_{F}=\norm{\matvec(A)-\matvec(B)}_{2}$ and $\langle A,B\rangle_{F}=\matvec(A)^{\top}\matvec(B)$. Hence, vectorization leaves both the Gaussian kernel and the kernel width unchanged, and the proposed test yields the same result for the matrix and vectorized representations.

The resulting $p$-values are reported in Table~\ref{tab:eeg-results}. At the 5\% significance level, the null hypothesis is rejected in all four comparisons for the Fp and F regions but is not rejected in any of the four comparisons for the P and O regions. These results are generally consistent with those reported by \citet{qiu2026global}. However, for the C and T regions, neither of their two tests detects significant differences in mean vector functions, whereas the proposed test detects significant distributional differences in Comparisons 1, 2, and 4 for the C region and in Comparisons 1, 2, and 3 for the T region. One possible reason is that the tests of \citet{qiu2026global} are designed to detect differences in mean vector functions, whereas the proposed test is designed to detect differences in distributions. Even when two populations have the same mean vector function, their distributions may still differ.

\begin{table}[!htbp]
\linespread{1.4}
\footnotesize
\centering
\begin{threeparttable}
\caption{\textit{The $p$-values of the four EEG data comparisons.}}\label{tab:eeg-results}
\setlength{\tabcolsep}{4.5mm}
\begin{tabular*}{\textwidth}{@{\extracolsep{\fill}}lcccccc}
\hline\hline
& Fp & F & C & P & O & T\\
\hline
Comparison 1 & $<0.0001$ & $0.0009$ & $0.0120$ & $0.0683$ & $0.3821$ & $0.0298$\\
Comparison 2 & $0.0009$ & $0.0015$ & $0.0061$ & $0.1670$ & $0.1468$ & $0.0227$\\
Comparison 3 & $0.0002$ & $<0.0001$ & $0.0529$ & $0.1318$ & $0.2634$ & $0.0301$\\
Comparison 4 & $0.0002$ & $0.0060$ & $0.0458$ & $0.2375$ & $0.2754$ & $0.1057$\\
\hline\hline
\end{tabular*}
\end{threeparttable}
\end{table}

\section{Concluding Remarks}\label{remark.sec}

In this paper, we propose and study an MMD-based test for equality of distributions with matched samples in separable metric spaces. The proposed statistic is constructed from within-set contrasts and accounts for dependence within each matched set. We establish its asymptotic null distribution and analyze its asymptotic power. The test is implemented using a three-cumulant matched $\chi^2$ approximation and a data-driven kernel width. Simulation studies show that the proposed test maintains accurate size control across different levels of within-set dependence. In contrast, the method developed for independent samples becomes increasingly conservative when such dependence is ignored. An EEG data analysis illustrates the proposed test using matched observations from the same subjects.

\section*{Acknowledgement}
Qiu's work was supported by the National Natural Science Foundation of China (NSFC) (12571281) and the Natural Science Foundation of Fujian Province, China (Grant No. 2024J01307). Zhang's work was supported by the National University of Singapore Academic Research Grant 26-0690-A0001.

\section*{Appendix}

\textbf{Proof of Theorem~\ref{thm:null-limit}}.
According to Mercer’s expansion (\ref{merc.exp}), for any $\textbf{X}, \textbf{X}'\iidsim\Pi$, we have
\bey\label{eq:supp-spectral-expansion}
H(\textbf{X},\textbf{X}')=\sum_{r=1}^{\infty}\lambda_r\psi_r(\textbf{X})\psi_r(\textbf{X}').
\eey
For any $r$ with $\lambda_r>0$, by (\ref{merc.exps}) and Fubini's theorem, we have
\bey
\lambda_r\E[\psi_r(\textbf{X})]&=&\int_{\mathcal{X}^k}\int_{\mathcal{X}^k}H(\textbf{X},\textbf{X}')
\psi_r(\textbf{X}')\,\Pi(\dd \textbf{X}')\Pi(\dd \textbf{X})\nonumber\\*
&=&\int_{\mathcal{X}^k}\left[\int_{\mathcal{X}^k}H(\textbf{X},\textbf{X}')\,\Pi(\dd \textbf{X})\right]\psi_r(\textbf{X}')\,\Pi(\dd \textbf{X}').\label{eq:supp-eigenfunction-centering}
\eey
Note that under Condition~(\ref{cond:null}), we have $P_1=\cdots=P_k=P$, thus the independence of $\textbf{X}$ and $\textbf{X}'$ together with the definition of $H(\cdot, \cdot)$ give
\bey\label{eq:kernel-degeneracy}
\E\!\left[H(\textbf{X},\textbf{X}')\mid \textbf{X}\right]=\E\!\left[H(\textbf{X},\textbf{X}')\mid \textbf{X}'\right]=\E\!\left[H(\textbf{X},\textbf{X}')\right]=0.
\eey
Hence, we have $\E[\psi_r(\textbf{X})]=0$,  whenever $\lambda_r \neq 0$ and $\E[\psi_r^2(\textbf{X})]=1$.

By~\eqref{teststat.equ} and~\eqref{eq:supp-spectral-expansion}, we have
\beyn
T_n=\sum_{r=1}^{\infty}\lambda_r B_{n,r},
\eeyn
where
\beyn
B_{n,r}=\frac{1}{n-1}\sum_{i\neq j}\psi_r(\textbf{X}_i)\psi_r(\textbf{X}_j).
\eeyn
Using the identity $\sum_{i\neq j}a_i a_j=\left(\sum_{i=1}^{n}a_i\right)^2-\sum_{i=1}^{n}a_i^2$, we obtain
\beyn
B_{n,r}&=&\frac{1}{n-1}\left[\left\{\sum_{i=1}^{n}\psi_r(\textbf{X}_i)\right\}^2
-\sum_{i=1}^{n}\psi_r^2(\textbf{X}_i)\right]\\*
&=&\frac{n}{n-1}\left[\left\{\frac{1}{\sqrt{n}}\sum_{i=1}^{n}\psi_r(\textbf{X}_i)\right\}^2
-\frac{1}{n}\sum_{i=1}^{n}\psi_r^2(\textbf{X}_i)\right].
\eeyn

For any fixed $q\geq1$, define $T_n^{(q)}=\sum_{r=1}^{q}\lambda_r B_{n,r}$. By~\eqref{eq:supp-eigenfunction-centering} and~\eqref{merc.exp}, the random vectors $\bigl(\psi_1(\textbf{X}_i),\ldots,\psi_q(\textbf{X}_i)\bigr)^{\top}$, $i=1,\ldots,n$, are i.i.d.\ with mean zero and covariance matrix $\bI_q$:
\beyn
\E\!\left[\bigl(\psi_1(\textbf{X}_i),\ldots,\psi_q(\textbf{X}_i)\bigr)^{\top}\right]=\bm 0,\qquad\Cov\!\left[\bigl(\psi_1(\textbf{X}_i),\ldots,\psi_q(\textbf{X}_i)\bigr)^{\top}\right]=\bI_q.
\eeyn
Hence, the multivariate central limit theorem yields
\beyn
\begin{pmatrix}\dfrac{1}{\sqrt{n}}\displaystyle\sum_{i=1}^{n}\psi_1(\textbf{X}_i)\\\vdots\\\dfrac{1}{\sqrt{n}}
\displaystyle\sum_{i=1}^{n}\psi_q(\textbf{X}_i)\end{pmatrix}
\dto\begin{pmatrix}Z_1\\\vdots\\Z_q\end{pmatrix}\sim N_q(\bm 0,\bI_q),
\eeyn
where $Z_1,Z_2,\ldots\iidsim \mathcal{N}(0,1)$.

Also, since $\E[\psi_r^2(\textbf{X}_i)]=1$, the strong law of large numbers
gives $n^{-1}\sum_{i=1}^{n}\psi_r^2(\textbf{X}_i)\asto1$
for $r=1,\ldots,q$.
Since $q$ is fixed,
\beyn
\begin{pmatrix}\dfrac{1}{n}\displaystyle\sum_{i=1}^{n}\psi_1^2(\textbf{X}_i)\\\vdots\\\dfrac{1}{n}
\displaystyle\sum_{i=1}^{n}\psi_q^2(\textbf{X}_i)\end{pmatrix}\asto\begin{pmatrix}1\\\vdots\\1\end{pmatrix}.
\eeyn
Together with $n/(n-1)\to1$, the continuous mapping theorem and Slutsky's theorem yield
\beyn
\bigl(B_{n,1},\ldots,B_{n,q}\bigr)^{\top}\dto\bigl(Z_1^2-1,\ldots,Z_q^2-1\bigr)^{\top}.
\eeyn
Therefore,
\bey\label{eq:supp-truncated-limit}
T_n^{(q)}=\sum_{r=1}^{q}\lambda_r B_{n,r}\dto T^{(q)}\stackrel{d}=\sum_{r=1}^{q}\lambda_r\bigl(Z_r^2-1\bigr).
\eey

Next, since $\E(B_{n,r})=0$, for any $r,s\geq1$,
\beyn
\Cov(B_{n,r},B_{n,s})=\frac{1}{(n-1)^2}\sum_{i\neq j}\sum_{l\neq m}\E\!\left[\psi_r(\textbf{X}_i)\psi_r(\textbf{X}_j)\psi_s(\textbf{X}_l)\psi_s(\textbf{X}_m)\right].
\eeyn
Any term in which one of $i,j,l,m$ appears only once has expectation zero. Since $i\neq j$ and $l\neq m$, the nonzero terms correspond only to $(i,j)=(l,m)$ or $(i,j)=(m,l)$. Each case contains $n(n-1)$ terms, and each expectation equals $\delta_{rs}$. Hence,
\bey\label{eq:supp-B-covariance}
\Cov(B_{n,r},B_{n,s})=\frac{2n}{n-1}\delta_{rs},\qquad\Var(B_{n,r})=\frac{2n}{n-1}.
\eey

Let $\varphi_X(t)=\E(e^{itX})$ denote the characteristic function of a random variable $X$. By \citet[p.~197]{Serfling1980}, we have
\beyn
\abs{\varphi_{T_n}(t)-\varphi_{T_n^{(q)}}(t)}\leq\abs{t}\left[\E\!\left[\left(T_n-T_n^{(q)}\right)^2\right]\right]^{1/2}.
\eeyn
Since $\E(B_{n,r})=0$, it follows from~\eqref{eq:supp-B-covariance} that
\beyn
\E\!\left[\left(T_n-T_n^{(q)}\right)^2\right]&=&\E\!\left[\left(\sum_{r=q+1}^{\infty}\lambda_r B_{n,r}\right)^2\right]\\*
&=&\sum_{r=q+1}^{\infty}\sum_{s=q+1}^{\infty}\lambda_r\lambda_s\Cov(B_{n,r},B_{n,s})\\*
&=&\frac{2n}{n-1}\sum_{r=q+1}^{\infty}\lambda_r^2.
\eeyn
By Condition~(\ref{cond:bounded}), we get
\beyn
\sum_{r=1}^{\infty}\lambda_r^2=\E[H^2(\textbf{X},\textbf{X}')]<\infty.
\eeyn
Thus, as $q\to\infty$, we have $\sum_{r=q+1}^{\infty}\lambda_r^2\to0$. Fix $t$, for any given $\varepsilon>0$, there exist $N_1$ and $Q_1$, depending on $\abs{t}$ and $\varepsilon$, such that whenever $n>N_1$ and $q>Q_1$,
\beyn
\left|\varphi_{T_n}(t)-\varphi_{T_n^{(q)}}(t)\right|\leq\varepsilon.
\eeyn

For any fixed $q>Q_1$, by~\eqref{eq:supp-truncated-limit},
as $n\to\infty$ we have
$T_n^{(q)}\dto T^{(q)}=\sum_{r=1}^{q}\lambda_r(Z_r^2-1)$.
Thus, there exists $N_2$, depending on $q$ and $\varepsilon$, such that whenever $n>N_2$,
\beyn
\left|\varphi_{T_n^{(q)}}(t)-\varphi_{T^{(q)}}(t)\right|\leq\varepsilon.
\eeyn

Finally, since $Z_1,Z_2,\ldots$ are independent, $\E(Z_r^2-1)=0$, and $\E(Z_r^2-1)^2=2$, we have
\beyn
\E\!\left[\left(T^{(q)}-T\right)^2\right]&=&\E\!\left[\left(\sum_{r=q+1}^{\infty}\lambda_r(Z_r^2-1)\right)^2\right]\\*
&=&\sum_{r=q+1}^{\infty}\lambda_r^2\E(Z_r^2-1)^2=2\sum_{r=q+1}^{\infty}\lambda_r^2.
\eeyn
Along the same lines as above, there exists $Q_2$, depending on $\abs{t}$ and $\varepsilon$, such that whenever $q>Q_2$,
\beyn
\left|\varphi_{T^{(q)}}(t)-\varphi_T(t)\right|\leq\varepsilon.
\eeyn
It follows that whenever $n\geq\max(N_1,N_2)$ and $q\geq\max(Q_1,Q_2)$, we have
\beyn
\left|\varphi_{T_n}(t)-\varphi_T(t)\right|&\leq&\left|\varphi_{T_n}(t)-\varphi_{T_n^{(q)}}(t)\right|+\left|\varphi_{T_n^{(q)}}(t)-\varphi_{T^{(q)}}(t)\right|+\left|\varphi_{T^{(q)}}(t)-\varphi_T(t)\right|\\*
&\leq&3\varepsilon.
\eeyn
Since $t$ is arbitrary, letting $\varepsilon\to0$ and applying L\'evy's continuity theorem yield
\beyn
T_n\dto T=\sum_{r=1}^{\infty}\lambda_r(Z_r^2-1).
\eeyn

This completes the proof of Theorem~\ref{thm:null-limit}.

\vspace{5mm}
\textbf{Proof of Theorem~\ref{thm:cumulants}}.
By~\eqref{eq:kernel-degeneracy} and the symmetry of $H(\cdot, \cdot)$, we have
$\E(h_{ij}\mid \textbf{X}_i)=\E(h_{ij}\mid \textbf{X}_j)=0$
and $\E(h_{ij})=0$ for all $i\neq j$. Thus,
\beyn
\kappa_1(T_n)=\E(T_n)=\frac{1}{n-1}\sum_{i\neq j}\E(h_{ij})=0.
\eeyn

Since $\E(T_n)=0$, the second cumulant of $T_n$ equals its variance. Thus,
\beyn
\kappa_2(T_n)=\Var(T_n)=\frac{1}{(n-1)^2}\sum_{i\neq j}\sum_{l\neq m}\E(h_{ij}h_{lm}).
\eeyn
If any of the indices $i,j,l,m$ appears only once, the corresponding expectation is zero. For example, if $i\notin\{j,l,m\}$, then by iterated expectations and the independence of $\textbf{X}_i$ from $(\textbf{X}_j,\textbf{X}_l,\textbf{X}_m)$,
\beyn
\E(h_{ij}h_{lm})&=&\E\!\left[h_{lm}\,\E(h_{ij}\mid \textbf{X}_j,\textbf{X}_l,\textbf{X}_m)\right]\\*
&=&\E\!\left[h_{lm}\,\E(h_{ij}\mid \textbf{X}_j)\right]=0.
\eeyn
Therefore, the only potentially nonzero terms correspond to $(i,j)=(l,m)$ or $(i,j)=(m,l)$. Each case contains $n(n-1)$ terms. Since $H(\cdot,\cdot)$ is symmetric, $h_{ij}=h_{ji}$, and hence
\beyn
\kappa_2(T_n)=\Var(T_n)=\frac{2}{(n-1)^2}\sum_{i\neq j}\E(h_{ij}^2)=\frac{2n}{n-1}\E(h_{12}^2).
\eeyn

Since $\E(T_n)=0$, the third cumulant of $T_n$ equals its third-order central moment about the origin. Thus,
\beyn
\kappa_3(T_n)=\E(T_n^3)=\frac{1}{(n-1)^3}\sum_{i\neq j}\sum_{l\neq m}\sum_{p\neq q}\E(h_{ij}h_{lm}h_{pq}).
\eeyn
By the same degeneracy argument, any term in which at least one of the indices $i,j,l,m,p,q$ appears only once has expectation zero. Under the restrictions $i\neq j$, $l\neq m$, and $p\neq q$, the potentially nonzero terms fall into two cases. First, all three ordered index pairs correspond to the same unordered pair: $\{i,j\}=\{l,m\}=\{p,q\}$. There are $\binom{n}{2}$ choices for the unordered pair, and each ordered pair has two orientations. Hence, the total number of such terms is $2^3\binom{n}{2}=4n(n-1)$. Second, exactly three distinct indices occur, each appearing twice. For each choice of three distinct indices, the three unordered index pairs are the three pairwise combinations of these indices. They can be assigned to $(i,j)$, $(l,m)$, and $(p,q)$ in $3!$ ways, and each ordered pair has two orientations. Hence, the total number of such terms is $3!\times2^3\times\binom{n}{3}=8n(n-1)(n-2)$. It follows that
\beyn
\kappa_3(T_n)&=&\E\!\left(T_n^3\right)=\frac{8}{(n-1)^3}\sum_{i<j}\E\!\left(h_{ij}^3\right)+\frac{3!\times2^3}{(n-1)^3}\sum_{i<j<l}\E\!\left(h_{ij}h_{il}h_{jl}\right)\\*
&=&\frac{1}{(n-1)^3}\left[4n(n-1)\E\!\left(h_{12}^3\right)+8n(n-1)(n-2)\E\!\left(h_{12}h_{13}h_{23}\right)\right].
\eeyn

Thus, the proof of Theorem~\ref{thm:cumulants} is complete.

\vspace{5mm}

\textbf{Proof of Theorem~\ref{thm:moment-consistency}}.
For any $\bx, \bx'\in \mathcal{X}$,
we have $\abs{K(\bx, \bx')}\leq B_K$. It follows that
$\abs{h_{ij}}\leq4\times\binom{k}{2}B_K=2k(k-1)B_K$.
Consequently, $\E(h_{12}^2)<\infty$,
$\E(\abs{h_{12}}^3)<\infty$, and
$\E(\abs{h_{12}h_{13}h_{23}})<\infty$.
Since $X_1,\ldots,X_n\iidsim\Pi$, the strong law of large numbers for $U$-statistics gives
\bey\label{eq:supp-U-lln-order2}
\binom{n}{2}^{-1}\sum_{1\leq i<j\leq n}h_{ij}^2\asto\E\!\left(h_{12}^2\right),\qquad\binom{n}{2}^{-1}\sum_{1\leq i<j\leq n}h_{ij}^3\asto\E\!\left(h_{12}^3\right),
\eey
and
\bey\label{eq:supp-U-lln-order3}
\binom{n}{3}^{-1}\sum_{1\leq i<j<l\leq n}h_{ij}h_{il}h_{jl}\asto\E\!\left(h_{12}h_{13}h_{23}\right).
\eey
Therefore,
\bey\label{eq:supp-M2-difference}
\widehat{M}_2-M_2=\frac{n}{n-1}\left[\binom{n}{2}^{-1}\sum_{1\leq i<j\leq n}h_{ij}^2-\E\!\left(h_{12}^2\right)\right]\asto0,
\eey
and 
\beyn
\widehat{M}_3-M_3&=&\frac{n(n-2)}{(n-1)^2}\left[\binom{n}{3}^{-1}\sum_{1\leq i<j<l\leq n}h_{ij}h_{il}h_{jl}-\E\!\left(h_{12}h_{13}h_{23}\right)\right]\\*
&&{}+\frac{n}{2(n-1)^2}\left[\binom{n}{2}^{-1}\sum_{1\leq i<j\leq n}h_{ij}^3-\E\!\left(h_{12}^3\right)\right]\asto0.
\eeyn

This concludes the proof of Theorem~\ref{thm:moment-consistency}.

\vspace{5mm}
\textbf{Proof of Theorem~\ref{thm:local-moments}}. For $1\leq i\neq j\leq n$
and $i=1,\ldots,n$, define
\begin{align}
T_{ij}
&=\sum_{1\leq\alpha<\beta\leq k}\Big\langle\big[\phi(\textbf{X}_{i\alpha})-\bm\mu_\alpha\big]-\big[\phi(\textbf{X}_{i\beta})-
\bm\mu_\beta\big],
\big[\phi(\textbf{X}_{j\alpha})-\bm\mu_\alpha\big]-\big[\phi(\textbf{X}_{j\beta})-
\bm\mu_\beta\big]\Big\rangle_{\Hcal},
\label{eq:Tij-definition}\\*
W_i
&=\sum_{1\leq\alpha<\beta\leq k}\Bigl\langle\big[\phi(\textbf{X}_{i\alpha})-\bm\mu_\alpha\big]-
\big[\phi(\textbf{X}_{i\beta})-\bm\mu_\beta\big], \bm h_\alpha-\bm h_\beta\Bigr\rangle_{\Hcal}.
\label{eq:Wi-definition}
\end{align}

Note that for $i\neq j$, $\textbf{X}_i$ and $\textbf{X}_j$ are independent, and $\E[\phi(\textbf{X}_{i\alpha})-\bm\mu_\alpha]=0$ for $\alpha=1,\ldots,k$ and $i=1,\ldots,n$; thus 
we have 
$\E(T_{ij})=0$, and hence $\E(\widetilde{T}_n)=(n-1)^{-1}\sum_{i\neq j}\E(T_{ij})=0$. For $\Var(\widetilde{T}_n)$, by~\eqref{eq:local-tilde-statistic}, we have
\beyn
\Var(\widetilde{T}_n)&=&\frac{1}{(n-1)^2}\sum_{i\neq j}\sum_{l\neq m}\E(T_{ij}T_{lm}).
\eeyn
Given the degeneracy of $T_{ij}$, the only terms that can be nonzero in the variance expansion are those for which $(i,j)=(l,m)$ or $(i,j)=(m,l)$. Since $T_{ij}=T_{ji}$, we have
\bey
\Var(\widetilde{T}_n)=\frac{2}{(n-1)^2}\sum_{i\neq j}\E(T_{ij}^2)=\frac{2n}{n-1}\E(T_{12}^2).\label{eq:supp-local-tilde-variance}
\eey
By the reproducing property and the boundedness of $K(\cdot,\cdot)$, we have $$\norm{\phi(\textbf{X}_{i\alpha})}_{\Hcal}=\sqrt{\langle\phi(\textbf{X}_{i\alpha}), \phi(\textbf{X}_{i\alpha})\rangle}=K(\textbf{X}_{i\alpha},\textbf{X}_{i\alpha})^{1/2}\leq \sqrt{B_K},$$ Thus, combining this with Jensen's inequality gives $\norm{\bm\mu_\alpha}_{\Hcal}=\norm{\E[\phi(\textbf{X}_{i\alpha})]}_{\Hcal}
\leq\E\norm{\phi(\textbf{X}_{i\alpha})}_{\Hcal}\leq\sqrt{B_K}$. Therefore, $\norm{\phi(\textbf{X}_{i\alpha})-\bm\mu_\alpha}_{\Hcal}\leq\norm{\phi(\textbf{X}_{i\alpha})}_{\Hcal}
+\norm{\bm\mu_\alpha}_{\Hcal}\leq2\sqrt{B_K}$, and consequently
\bey\label{eq:supp-centered-difference-bound}
\norm{[\phi(\textbf{X}_{i\alpha})-\bm\mu_\alpha]-[\phi(\textbf{X}_{i\beta})
-\bm\mu_\beta]}_{\Hcal}\leq4\sqrt{B_K}.
\eey
Therefore, by the Cauchy--Schwarz inequality, it follows that
\beyn
\left|\Big\langle\big[\phi(\textbf{X}_{i\alpha})-\bm\mu_\alpha\big]-\big[\phi(\textbf{X}_{i\beta})-
\bm\mu_\beta\big],
\big[\phi(\textbf{X}_{j\alpha})-\bm\mu_\alpha\big]-\big[\phi(\textbf{X}_{j\beta})-
\bm\mu_\beta\big]\Big\rangle_{\Hcal}\right|\leq16B_K.
\eeyn
Thus, by the definition \eqref{eq:Tij-definition}, it follows that $\abs{T_{ij}}\leq 8k(k-1)B_K$, and hence $\E(T_{12}^2)\leq64k^2(k-1)^2B_K^2$. So by \eqref{eq:supp-local-tilde-variance}, it follows that
$\Var(\widetilde{T}_n)\leq256k^2(k-1)^2B_K^2$.

Similarly, since $\E[\phi(\textbf{X}_{i\alpha})-\mu_\alpha]=0$, we have $\E(W_i)=0$, and hence $\E(Q_n)=0$. In addition, since $W_1,\ldots,W_n$ are i.i.d., we have
\beyn
\Var(Q_n)=\Var\!\left[n^{-\left(\frac{1}{2}-\Delta\right)}\sum_{i=1}^{n}W_i\right]=n^{2\Delta}\Var(W_1).
\eeyn
Furthermore, by~\eqref{eq:supp-centered-difference-bound} and the Cauchy--Schwarz inequality, we have
\bey
\abs{W_i}&\leq&\sum_{\alpha<\beta}\norm{[\phi(\textbf{X}_{i\alpha})-\bm\mu_\alpha]
-[\phi(\textbf{X}_{i\beta})-\bm\mu_\beta]}_{\Hcal}\norm{\bm h_\alpha-\bm h_\beta}_{\Hcal}\nonumber\\*
&\leq&4\sqrt{B_K}\sum_{\alpha<\beta}\norm{\bm h_\alpha-\bm h_\beta}_{\Hcal}.\label{eq:supp-W-bound}
\eey
Therefore, 
\beyn
\Var(W_1)=\E(W_1^2)&\leq&16B_K\Big(\sum_{\alpha<\beta}\norm{\bm h_\alpha-\bm h_\beta}_{\Hcal}\Big)^2\\*
&\leq&16B_K\binom{k}{2}\sum_{\alpha<\beta}\norm{\bm h_\alpha-\bm h_\beta}_{\Hcal}^2\\*
&\leq&8k(k-1)B_KB_{\bm h},
\eeyn
where the second inequality follows from the Cauchy--Schwarz inequality and the last from the definition of $B_{\bm h}$. 

This completes the proof of Theorem~\ref{thm:local-moments}.

\vspace{5mm}
\textbf{Proof of Theorem~\ref{thm:local-power}}.
By Theorem~\ref{thm:local-moments}, we have $\E(\widetilde{T}_n)=0$, $\Var(\widetilde{T}_n)=O(1)$, and  recalling the definition of $W_i$ in\eqref{eq:Wi-definition},  we have $\Var(Q_n)=n^{2\Delta}\Var(W_1)$. 
By the nondegeneracy condition~\eqref{eq:local-nondegeneracy}, there exists a constant $c_W>0$ such that $\Var(W_1)\geq c_W$.
Therefore, $\E\!\left\{\widetilde{T}_n/\sqrt{\Var(Q_n)}\right\}=0$, while
\beyn
\Var\!\left\{\frac{\widetilde{T}_n}{\sqrt{\Var(Q_n)}}\right\}=\frac{\Var(\widetilde{T}_n)}{\Var(Q_n)}\leq\frac{O(1)}{c_Wn^{2\Delta}}\to0.
\eeyn
Chebyshev's inequality then yields $\widetilde{T}_n/\sqrt{\Var(Q_n)}\stackrel{p}\longrightarrow 0$, and and hence (a) is proved.

To show (b), since $Q_n=n^\Delta n^{-1/2}\sum_{i=1}^{n}W_i$, and note that the random variables $W_1,\ldots,W_n$ are i.i.d. with $\E(W_i)=0$, thus we have
\bey\label{eq:supp-standardized-Q}
\frac{Q_n}{\sqrt{\Var(Q_n)}}=\frac{n^\Delta\dfrac{1}{\sqrt{n}}\displaystyle\sum_{i=1}^{n}W_i}{\sqrt{n^{2\Delta}\Var(W_1)}}=\frac{\displaystyle\sum_{i=1}^{n}W_i}{\sqrt{n\Var(W_1)}}.
\eey
In addition,  since $\E\!\left\{W_i/\sqrt{n\Var(W_1)}\right\}=0$ and $\Var\!\left\{W_i/\sqrt{n\Var(W_1)}\right\}=1/n$. Hence 
it remains to verify the Lindeberg condition. By~\eqref{eq:supp-W-bound},
\beyn
\abs{W_i}\leq4\sqrt{B_K}\sum_{1\leq\alpha<\beta\leq k}\norm{\bm h_\alpha-\bm h_\beta}_{\Hcal}<\infty.
\eeyn
Moreover,~\eqref{eq:local-nondegeneracy} implies that $\sqrt{n\Var(W_1)}\to\infty$. Therefore, for any $\varepsilon>0$, the indicator $\ind\!\left\{\abs{W_i}>\varepsilon\sqrt{n\Var(W_1)}\right\}$ is identically zero for all sufficiently large $n$, and hence
\beyn
\frac{1}{n\Var(W_1)}\sum_{i=1}^{n}\E\!\left[W_i^2\ind\!\left\{\abs{W_i}>\varepsilon\sqrt{n\Var(W_1)}\right\}\right]\longrightarrow0.
\eeyn
Thus, the Lindeberg condition holds, and so the Lindeberg--Feller central limit theorem and~\eqref{eq:supp-standardized-Q} give
\beyn
\frac{Q_n}{\sqrt{\Var(Q_n)}}\dto\mathcal{N}(0,1).
\eeyn

To show (c), combining these results with~\eqref{eq:local-decomposition}, we obtain
\beyn
\frac{T_n-n^{2\Delta}\displaystyle\sum_{\alpha<\beta}\norm{\bm h_\alpha-\bm h_\beta}_{\Hcal}^{2}}{2\sqrt{\Var(Q_n)}}=\frac{\widetilde{T}_n}{2\sqrt{\Var(Q_n)}}
+\frac{Q_n}{\sqrt{\Var(Q_n)}}.
\eeyn
By Slutsky's theorem,
\beyn
\frac{T_n-n^{2\Delta}\displaystyle\sum_{\alpha<\beta}\norm{\bm h_\alpha-\bm h_\beta}_{\Hcal}^{2}}{2\sqrt{\Var(Q_n)}}\dto\mathcal{N}(0,1).
\eeyn
Therefore,
\beyn
P(T_n\geq C_\varepsilon)&=&P\!\left(\frac{T_n-n^{2\Delta}\displaystyle\sum_{\alpha<\beta}
\norm{\bm h_\alpha-\bm h_\beta}_{\Hcal}^{2}}{2\sqrt{\Var(Q_n)}}\geq\frac{C_\varepsilon-n^{2\Delta}
\displaystyle\sum_{\alpha<\beta}\norm{\bm h_\alpha-\bm h_\beta}_{\Hcal}^{2}}{2\sqrt{\Var(Q_n)}}\right)\\*
&=&1-\Phi\!\left(\frac{C_\varepsilon-n^{2\Delta}\displaystyle\sum_{\alpha<\beta}
\norm{\bm h_\alpha-\bm h_\beta}_{\Hcal}^{2}}{2n^\Delta\sqrt{\Var(W_1)}}\right)+o(1)\\*
&=&\Phi\!\left(\frac{n^{2\Delta}\displaystyle\sum_{\alpha<\beta}\norm{\bm h_\alpha-\bm h_\beta}_{\Hcal}^{2}
-C_\varepsilon}{2n^\Delta\sqrt{\Var(W_1)}}\right)+o(1)\\*
&=&\Phi\!\left(\frac{n^\Delta\displaystyle\sum_{\alpha<\beta}
\norm{\bm h_\alpha-\bm h_\beta}_{\Hcal}^{2}}{2\sqrt{\Var(W_1)}}\right)[1+o(1)]\to1.
\eeyn

All assertions of Theorem~\ref{thm:local-power} have now been proved.

\bibliographystyle{apalike}
\bibliography{MMD_test}

@article{abadie2002bootstrap,
  title={Bootstrap tests for distributional treatment effects in instrumental variable models},
  author={Abadie, Alberto},
  journal={Journal of the American Statistical Association},
  volume={97},
  number={457},
  pages={284--292},
  year={2002},
  publisher={Taylor \& Francis}
}

@article{acal2023basis,
  title={Basis expansion approaches for functional analysis of variance with repeated measures},
  author={Acal, Christian and Aguilera, Ana M},
  journal={Advances in Data Analysis and Classification},
  volume={17},
  number={2},
  pages={291--321},
  year={2023},
  publisher={Springer}
}

@article{anderson1952asymptotic,
  author = {Anderson, Theodore W. and Darling, Donald A.},
  title = {Asymptotic theory of certain ``goodness of fit'' criteria based on stochastic processes},
  journal = {Annals of Mathematical Statistics},
  year = {1952},
  volume = {23},
  number = {2},
  pages = {193--212},
  doi = {10.1214/aoms/1177729437}
}

@article{anderson1954test,
  author = {Anderson, Theodore W. and Darling, Donald A.},
  title = {A test of goodness of fit},
  journal = {Journal of the American Statistical Association},
  year = {1954},
  volume = {49},
  number = {268},
  pages = {765--769}
}

@article{bera2013smooth,
  author = {Bera, Anil K. and Ghosh, Aurobindo and Xiao, Zhijie},
  title = {A smooth test for the equality of distributions},
  journal = {Econometric Theory},
  year = {2013},
  volume = {29},
  number = {2},
  pages = {419--446},
  doi = {10.1017/S0266466612000370}
}

@article{chakraborty2021new,
  title={A new framework for distance and kernel-based metrics in high dimensions},
  author={Chakraborty, Shubhadeep and Zhang, Xianyang},
  journal={Electronic Journal of Statistics},
  volume={15},
  number={2},
  pages={5455--5522},
  year={2021},
  publisher={The Institute of Mathematical Statistics and the Bernoulli Society}
}

@article{cramer1928composition,
  author = {Cramér, Harald},
  title = {On the composition of elementary errors},
  journal = {Scandinavian Actuarial Journal},
  year = {1928},
  volume = {1928},
  number = {1},
  pages = {13--74},
  doi = {10.1080/03461238.1928.10416862}
}

@article{fan1996test,
  author = {Fan, Jianqing},
  title = {Test of significance based on wavelet thresholding and Neyman's truncation},
  journal = {Journal of the American Statistical Association},
  year = {1996},
  volume = {91},
  number = {434},
  pages = {674--688},
  doi = {10.1080/01621459.1996.10476936}
}

@article{gao2023two,
  title={Two sample testing in high dimension via maximum mean discrepancy},
  author={Gao, Hanjia and Shao, Xiaofeng},
  journal={Journal of Machine Learning Research},
  volume={24},
  number={304},
  pages={1--33},
  year={2023}
}

@article{gretton2009fast,
  title={A fast, consistent kernel two-sample test},
  author={Gretton, Arthur and Fukumizu, Kenji and Harchaoui, Zaid and Sriperumbudur, Bharath K},
  journal={Advances in neural information processing systems},
  volume={22},
  year={2009}
}

@article{gretton2012kernel,
  author  = {Gretton, Arthur and Borgwardt, Karsten M. and Rasch, Malte J. and Sch{\"o}lkopf, Bernhard and Smola, Alexander},
  title   = {A kernel two-sample test},
  journal = {Journal of Machine Learning Research},
  year    = {2012},
  volume  = {13},
  pages   = {723--773}
}

@book{lehmann2005testing,
  author = {Lehmann, Erich L. and Romano, Joseph P.},
  title = {Testing Statistical Hypotheses},
  edition = {3rd},
  publisher = {Springer},
  year = {2005},
  note = {Section 15.2}
}

@article{liu2015two,
  author = {Liu, Dongdong and Lin, Zhen and Ghosh, Subhabrata},
  title = {Two-sample tests in high dimensions via random projections},
  journal = {Journal of Multivariate Analysis},
  year = {2015},
  volume = {136},
  pages = {146--164},
  doi = {10.1016/j.jmva.2014.12.004}
}

@article{heller2016consistent,
  title={Consistent distribution-free $ K $-sample and independence tests for univariate random variables},
  author={Heller, Ruth and Heller, Yair and Kaufman, Shachar and Brill, Barak and Gorfine, Malka},
  journal={Journal of Machine Learning Research},
  volume={17},
  number={29},
  pages={1--54},
  year={2016}
}

@book{hajek1999theory,
  author    = {H\'{a}jek, Jaroslav and \v{S}id\'{a}k, Zbyn\v{e}k and Sen, Pranab K.},
  title     = {Theory of Rank Tests},
  edition   = {2nd},
  publisher = {Academic Press},
  address   = {San Diego, CA},
  year      = {1999}
}

@article{hallin2002optimal,
  author  = {Hallin, Marc and Paindaveine, Davy},
  title   = {Optimal rank-based tests for multivariate location},
  journal = {Journal of the American Statistical Association},
  year    = {2002},
  volume  = {97},
  number  = {460},
  pages   = {1103--1113},
  doi     = {10.1198/016214502388618727}
}

@article{hall2002permutation,
  author  = {Hall, Peter and Tajvidi, Nader},
  title   = {Permutation tests for equality of distributions in high-dimensional settings},
  journal = {Biometrika},
  year    = {2002},
  volume  = {89},
  number  = {2},
  pages   = {359--374},
  doi     = {10.1093/biomet/89.2.359}
}

@article{ji2027glht,
  title={{GLHT} problem for multivariate functional data with repeated observations},
  author={Ji, Yuejiao and Qiu, Zhiping and Chen, Xiaoping and Zhang, Jin-Ting},
  journal={Statistics and Computing},
  volume={37},
  number={1},
  pages={23},
  year={2027},
  publisher={Springer}
}

@article{kim2020robust,
  author  = {Kim, Ilmun and Balakrishnan, Sivaraman and Wasserman, Larry},
  title   = {Robust multivariate nonparametric tests via projection-averaging},
  journal = {The Annals of Statistics},
  year    = {2020},
  volume  = {48},
  number  = {6},
  pages   = {3417--3441},
  doi     = {10.1214/20-AOS1996}
}

@article{kolmogorov1933sulla,
  author = {Kolmogorov, Andrey N.},
  title = {Sulla determinazione empirica di una legge di distribuzione},
  journal = {Giornale dell'Istituto Italiano degli Attuari},
  year = {1933},
  volume = {4},
  pages = {83--91}
}

@article{kullback1951information,
  author  = {Kullback, Solomon and Leibler, Richard A.},
  title   = {On information and sufficiency},
  journal = {Annals of Mathematical Statistics},
  year    = {1951},
  volume  = {22},
  number  = {1},
  pages   = {79--86},
  doi     = {10.1214/aoms/1177729694}
}

@book{kullback1997information,
  author    = {Kullback, Solomon},
  title     = {Information Theory and Statistics},
  publisher = {Courier Corporation},
  address   = {North Chelmsford, MA},
  year      = {1997}
}

@book{levin2017markov,
  author    = {Levin, David A. and Peres, Yuval},
  title     = {Markov Chains and Mixing Times},
  volume    = {107},
  publisher = {American Mathematical Society},
  address   = {Providence, RI},
  year      = {2017}
}

@article{liese2006divergences,
  author  = {Liese, Friedrich and Vajda, Igor},
  title   = {On divergences and informations in statistics and information theory},
  journal = {IEEE Transactions on Information Theory},
  year    = {2006},
  volume  = {52},
  number  = {10},
  pages   = {4394--4412},
  doi     = {10.1109/TIT.2006.881731}
}

@article{liu2022logrank,
  author  = {Liu, Linxi and Meng, Yang and Wu, Xiaoru and Ying, Zhiliang and Zheng, Tian},
  title   = {Log-rank-type tests for equality of distributions in high-dimensional spaces},
  journal = {Journal of Computational and Graphical Statistics},
  year    = {2022},
  volume  = {31},
  number  = {4},
  pages   = {1384--1396},
  doi     = {10.1080/10618600.2022.2051530}
}

@article{mann1947test,
  author = {Mann, Henry B. and Whitney, Donald R.},
  title = {On a test of whether one of two random variables is stochastically larger than the other},
  journal = {Annals of Mathematical Statistics},
  year = {1947},
  volume = {18},
  number = {1},
  pages = {50--60},
  doi = {10.1214/aoms/117730491}
}

@article{martinez2011repeated,
  title={Repeated measures analysis for functional data},
  author={Mart{\'\i}nez-Camblor, Pablo and Corral, Norberto},
  journal={Computational Statistics and Data Analysis},
  volume={55},
  number={12},
  pages={3244--3256},
  year={2011},
  publisher={Elsevier}
}

@article{nguyen2010estimating,
  author  = {Nguyen, XuanLong and Wainwright, Martin J. and Jordan, Michael I.},
  title   = {Estimating divergence functionals and the likelihood ratio by convex risk minimization},
  journal = {IEEE Transactions on Information Theory},
  year    = {2010},
  volume  = {56},
  number  = {11},
  pages   = {5847--5861},
  doi     = {10.1109/TIT.2010.2068870}
}

@article{pelletier2024manifold,
  author  = {Pelletier, Bruno and Pudlo, Pierre},
  title   = {Manifold energy two-sample test},
  journal = {Electronic Journal of Statistics},
  year    = {2024},
  volume  = {18},
  number  = {1},
  pages   = {1391--1423},
  doi     = {10.1214/23-EJS2203}
}

@article{qiu2026global,
  title={Global tests for detecting change in mean vector functions of multivariate functional data with repeated observations},
  author={Qiu, Zhiping and Lin, Wei and Tu, Xiaming and Zhang, Jin-Ting},
  journal={Journal of Multivariate Analysis},
  volume={214},
  pages={105615},
  year={2026},
  publisher={Elsevier},
  doi={10.1016/j.jmva.2026.105615}
}

@article{ramdas2015decreasing,
  author  = {Ramdas, Aaditya and B{\'o}czky, Bence and Singh, Aarti},
  title   = {On the decreasing power of kernel and distance based nonparametric hypothesis tests in high dimensions},
  journal = {arXiv preprint arXiv:1406.2083},
  year    = {2015}
}

@inproceedings{renyi1961measures,
  author    = {R{\'e}nyi, Alfr{\'e}d},
  title     = {On measures of entropy and information},
  booktitle = {Proceedings of the Fourth Berkeley Symposium on Mathematical Statistics and Probability, Volume 1: Contributions to the Theory of Statistics},
  publisher = {University of California Press},
  address   = {Berkeley, California, USA},
  year      = {1961},
  pages     = {547--561}
}

@article{SchalkEtAl2009,
  author = {Schalk, Gerwin},
  title = {{EEG Motor Movement/Imagery Dataset}},
  journal = {{PhysioNet}},
  year = {2009},
  month = sep,
  note = {Version 1.0.0},
  doi = {10.13026/C28G6P},
  url = {https://doi.org/10.13026/C28G6P}
}

@article{seguy2025multivariate,
  author  = {Seguy, Vivien and Cuturi, Marco and Peyr{\'e}, Gabriel},
  title   = {Multivariate Distribution-Free Nonparametric Testing: Generalizing Wilcoxon’s Tests via Optimal Transport},
  journal = {arXiv preprint arXiv:2503.12236},
  year    = {2025}
}

@article{sejdinovic2013equivalence,
  author  = {Sejdinovic, Dino and Sriperumbudur, Bharath and Gretton, Arthur and Fukumizu, Kenji},
  title   = {Equivalence of distance-based and {RKHS}-based statistics in hypothesis testing},
  journal = {The Annals of Statistics},
  year    = {2013},
  volume  = {41},
  number  = {5},
  pages   = {2263--2291},
  doi     = {10.1214/13-AOS1140}
}

@book{Serfling1980,
  author = {Serfling, R. J.},
  title = {Approximation Theorems of Mathematical Statistics},
  publisher = {Wiley},
  address = {New York},
  year = {1980}
}

@book{shawe-taylor2004kernel,
  title={Kernel Methods for Pattern Analysis},
  author={Shawe-Taylor, John and Cristianini, Nello},
  year={2004},
  publisher={Cambridge University Press},
  address={Cambridge}
}

@article{smaga2019repeated,
  title={Repeated measures analysis for functional data using {Box}-Type approximation: with applications},
  author={Smaga, Lukasz},
  journal={REVSTAT-Statistical Journal},
  volume={17},
  number={4},
  pages={523--549},
  year={2019}
}

@article{smaga2020note,
  title={A note on repeated measures analysis for functional data},
  author={Smaga, {\L}ukasz},
  journal={AStA Advances in Statistical Analysis},
  volume={104},
  number={1},
  pages={117--139},
  year={2020},
  publisher={Springer}
}

@article{smaga2024SIT,
  title={Functional repeated measures analysis of variance
 and its application},
  author={Kurylo,Katarzyna and Smaga, {\L}ukasz},
  journal={STATISTICS IN TRANSITION},
  volume={24},
  number={2},
  pages={185--204},
  year={2024}
}

@article{smirnov1939estimation,
  author = {Smirnov, Nikolai V.},
  title = {On the estimation of the discrepancy between empirical curves of distribution for two independent samples},
  journal = {Bulletin mathématique de l'Université de Moscou},
  year = {1939},
  volume = {2},
  number = {2},
  pages = {1--16}
}

@article{szekely2004testing,
  author = {Székely, Gábor J. and Rizzo, Maria L.},
  title = {Testing for equality of distributions via energy statistics},
  journal = {Statistical Science},
  year = {2004},
  volume = {19},
  number = {4},
  pages = {446--454},
  doi = {10.1214/08834230400000550}
}

@article{szekely2013energy,
  author = {Székely, Gábor J. and Rizzo, Maria L.},
  title = {Energy statistics: A class of statistics based on distances},
  journal = {Journal of Statistical Planning and Inference},
  year = {2013},
  volume = {143},
  number = {8},
  pages = {1249--1272},
  doi = {10.1016/j.jspi.2013.03.018}
}

@book{vonmises1931,
  author = {von Mises, Richard},
  title = {Wahrscheinlichkeitsrechnung und ihre Anwendung in der Statistik und theoretischen Physik},
  publisher = {Deuticke},
  address = {Leipzig},
  year = {1931}
}

@book{Wainwright2019,
  author = {Wainwright, M. J.},
  title = {High-Dimensional Statistics: A Non-Asymptotic Viewpoint},
  publisher = {Cambridge University Press},
  year = {2019}
}

@article{wang2005divergence,
  author  = {Wang, Qing and Kulkarni, Sanjeev R. and Verd{\'u}, Sergio},
  title   = {Divergence estimation of continuous distributions based on data-dependent partitions},
  journal = {IEEE Transactions on Information Theory},
  year    = {2005},
  volume  = {51},
  number  = {9},
  pages   = {3064--3074},
  doi     = {10.1109/TIT.2005.853338}
}

@article{wilcoxon1945individual,
  author = {Wilcoxon, Frank},
  title = {Individual comparisons by ranking methods},
  journal = {Biometrics Bulletin},
  year = {1945},
  volume = {1},
  number = {6},
  pages = {80--83},
  doi = {10.2307/3001968}
}

@article{xu2025asymptotic,
  author  = {Xu, Kai},
  title   = {Asymptotic distribution‐free tests related to maximum mean discrepancy},
  journal = {Scandinavian Journal of Statistics},
  year    = {2025},
  volume  = {52},
  number  = {4},
  pages   = {2110--2127},
  doi     = {10.1111/sjos.70019}
}

@article{Zhang2005,
  author = {Zhang, J.-T.},
  title = {Approximate and asymptotic distributions of chi-squared-type mixtures with applications},
  journal = {Journal of the American Statistical Association},
  volume = {100},
  number = {469},
  pages = {273--285},
  year = {2005}
}

@article{zhang2024testing,
  author = {Zhang, J.-T. and Guo, J. and Zhou, B.},
  title = {Testing equality of several distributions in separable metric spaces: A maximum mean discrepancy based approach},
  journal = {Journal of Econometrics},
  volume = {239},
  number = {2},
  pages = {105286},
  year = {2024},
  doi = {10.1016/j.jeconom.2022.03.007}
}

@article{zhou2024new,
  author  = {Zhou, Bu and Ong, Zhi Peng and Zhang, Jin-Ting},
  title   = {A new maximum mean discrepancy based two-sample test for equal distributions in separable metric spaces},
  journal = {Statistics and Computing},
  year    = {2024},
  volume  = {34},
  number  = {5},
  doi     = {10.1007/s11222-024-10483-9}
}

@article{zhu2021permutation,
  author  = {Zhu, Jia and Shao, Xiaofeng},
  title   = {Permutation kernel two-sample tests in high dimensions},
  journal = {Statistica Sinica},
  year    = {2021},
  volume  = {31},
  number  = {4},
  pages   = {1889--1910},
  doi     = {10.5705/ss.202020.0324}
}

\end{spacing}

\end{document}